\documentclass[10pt]{amsart}
\usepackage{amssymb}
\usepackage{amsthm,amsmath}
\usepackage{cite}
\usepackage{graphicx}
\usepackage{MnSymbol}
\usepackage[all]{xy}

\title[Principal Indefinite Sums]{Principal Indefinite Sums Vanishing at Infinity}

\author{Thomas Lamby}
\address{Ghent University, Department of Mathematics, Krijgslaan 297, Building S8, B-9000 Gent, Belgium}\thanks{Corresponding author: Thomas Lamby, Ghent University, Department of Mathematics, Krijgslaan 297, Building S8, B-9000 Gent, Belgium. Email: thomas.lamby[at]ugent.be}
\email{thomas.lamby[at]ugent.be}

\author{Jean-Luc Marichal}
\address{University of Luxembourg, Department of Mathematics, Maison du Nombre, 6, avenue de la Fonte, L-4364 Esch-sur-Alzette, Luxembourg}
\email{jean-luc.marichal[at]uni.lu}

\date{December 15, 2026}

\begin{document}

\theoremstyle{plain}

\newtheorem{theorem}{Theorem}[section]
\newtheorem{lemma}[theorem]{Lemma}
\newtheorem{proposition}[theorem]{Proposition}
\newtheorem{corollary}[theorem]{Corollary}
\newtheorem{fact}[theorem]{Fact}

\theoremstyle{definition}

\newtheorem{definition}[theorem]{Definition}

\newtheorem{ex}[theorem]{Example}
    \newenvironment{example}
    {\renewcommand{\qedsymbol}{$\lozenge$}
    \pushQED{\qed}\begin{ex}}
    {\popQED\end{ex}}

\newtheorem{rem}[theorem]{Remark}
    \newenvironment{remark}
    {\renewcommand{\qedsymbol}{$\lozenge$}
    \pushQED{\qed}\begin{rem}}
    {\popQED\end{rem}}

\theoremstyle{remark}

\newtheorem*{claim}{Claim}

\newcommand{\R}{\mathbb{R}}
\newcommand{\C}{\mathbb{C}}
\newcommand{\N}{\mathbb{N}}
\newcommand{\Z}{\mathbb{Z}}
\newcommand{\Q}{\mathbb{Q}}
\renewcommand{\S}{\mathrm{S}}
\renewcommand{\Re}{\mathop{\mathrm{Re}}}
\renewcommand{\Im}{\mathop{\mathrm{Im}}}
\newcommand{\cC}{\mathcal{C}}
\newcommand{\cD}{\mathcal{D}}
\newcommand{\cK}{\mathcal{K}}
\newcommand{\cR}{\mathcal{R}}
\newcommand{\emptybox}{\mathstrut^{\mathstrut}_{\mathstrut}}
\newcommand{\dom}{\mathrm{dom}}
\newcommand{\ran}{\mathrm{ran}}
\newcommand{\li}{\,\mathrm{li}}

\def\DeltaS#1{{\mathop{\Delta}\limits_{#1}}}
\def\tchoose#1#2{{\textstyle{{{#1}\choose{#2}}}}}
\def\parag#1{\medskip\noindent{\textbf{#1{\,}}}}
\newcommand{\jlm}[1]{\marginpar{\hrule\medskip\tiny JL: #1}}

\begin{abstract}
Among principal indefinite sums, those that vanish at infinity form a particularly natural class to study. We develop a framework for investigating this class by organizing the functions into a hierarchy according to their rates of decay. We also establish regularity results for these sums, with particular emphasis on their asymptotic behavior and differentiability. The theory encompasses the polygamma functions and the Hurwitz zeta function, whose asymptotic properties provide important examples of the general results. Finally, we derive analogues of classical identities for the log-gamma function, including Raabe's formula and Gauss' multiplication formula. These results contribute to the development of a systematic theory of principal indefinite sums.
\end{abstract}



\maketitle

%------------------------------------------------------------------------------------
\section{Introduction}

\emph{Indefinite sums} \cite[p.\ 48]{GraKnuPat94}, and in particular \emph{principal indefinite sums} \cite{LamMar,MarZen22,MarZen24}, are fundamental objects in analysis, as they serve as discrete analogues of antiderivatives. In this paper, we focus on principal indefinite sums defined on $\R_+=(0,\infty)$ that vanish at infinity. This broad class includes, among others, the polygamma functions, the Hurwitz zeta function, and its multiple analogues due to Barnes.

We begin by briefly recalling the notion of a principal indefinite sum. Let $\N$ denote the set of nonnegative integers, and let $\N^*=\N\setminus\{0\}$. For any $p\in\N$ and any $\S\in\{\N^*,\R_+\}$, we let $\cD_{\S}^p$ denote the class of functions $f\colon\R_+\to\R$ such that
$$
\Delta^p f(x)\to 0\qquad\text{as $x\to_{\S}\infty$}
$$
(i.e., as $x$ tends to infinity with $x\in\S$). We also let $\cK^p$ denote the class of functions $f\colon\R_+\to\R$ that are eventually $p$-convex or eventually $p$-concave (see Definition~\ref{de:pconvpconc} below).

One can show that if a function $g$ lies in $\cD^p_{\N^*}\cap\cK^p$ for some $p\in\N$, then there exists a unique (up to an additive constant) solution $f\colon\R_+\to\R$ lying in $\cK^p$ to the equation $\Delta f=g$ on $\R_+$, where $\Delta$ denotes the classical forward difference operator (see Theorem~\ref{thm:int21}). Among these solutions, the one satisfying $f(1)=0$, denoted by $f=\Sigma g$, is uniquely determined by
\begin{equation}\label{eq:SigmagDef55}
\Sigma g(x) ~=~ \lim_{n\to\infty}f_n^p[g](x)\qquad (x>0),
\end{equation}
where
\begin{equation}\label{eq:fnpg55}
f_n^p[g](x) ~=~ \sum_{k=1}^{n-1}g(k)-\sum_{k=0}^{n-1}g(x+k)+\sum_{j=1}^p\tchoose{x}{j}\,\Delta^{j-1}g(n).
\end{equation}
The family of functions $c+\Sigma g$, where $c\in\R$, is called the \emph{principal indefinite sum} of $g$. For background material and examples, see \cite{LamMar,MarZen22,MarZen24}.

A prominent example is given by $g(x)=\ln x$ and $p=1$. In this case, we obtain
$$
\Sigma g(x) ~=~ \ln\Gamma(x),
$$
where $\Gamma(x)$ denotes \emph{Euler's gamma function}, defined here via \emph{Gauss' limit}
$$
\Gamma(x) ~=~ \lim_{n\to\infty}\,\frac{n!\, n^x}{x(x+1)\,\cdots\, (x+n)}\qquad (x>0).
$$ 
With some abuse of terminology, we may say that the principal indefinite sum of the logarithm function is the log-gamma function. This statement is precisely the additive version of \emph{Bohr--Mollerup's characterization} of the gamma function \cite{BohMol22}.

As a second example, consider the reciprocal function $g(x)=1/x$ and take $p=0$. In this situation, we obtain (see \cite[Section 10.2]{MarZen22} and \cite[Section 1.3]{SriCho12})
$$
\Sigma g(x) ~=~ \psi(x)+\gamma,
$$
where $\gamma$ is the \emph{Euler--Mascheroni constant} and $\psi\colon\R_+\to\R$ is the \emph{digamma function} defined by
$$
\psi(x) ~=~ -\gamma-\frac{1}{x}+\sum_{k=1}^{\infty}\Big(\frac{1}{k}-\frac{1}{x+k}\Big)\qquad (x>0).
$$
As in the previous example, one may say that the principal indefinite sum of the reciprocal function is the digamma function.

As a third example, let $\nu\in\N^*$, and consider the function
$$
g_{\nu}(x) ~=~ D^{\nu}_x\,\frac{1}{x} ~=~ (-1)^{\nu}\,\frac{\nu !}{x^{\nu +1}}\qquad (x>0),
$$
and again take $p=0$. We then obtain (see \cite[Section 10.3]{MarZen22} and \cite[Section 1.3]{SriCho12})
$$
\Sigma g_{\nu}(x) ~=~ \psi^{(\nu)}(x)-\psi^{(\nu)}(1)\qquad (x>0),
$$
where $\psi^{(\nu)}\colon\R_+\to\R$ denotes the $\nu$th derivative of the digamma function, defined by
$$
\psi^{(\nu)}(x) ~=~ (-1)^{\nu -1}\,\sum_{k=0}^{\infty}\frac{\nu !}{(x+k)^{\nu +1}}\qquad (x>0).
$$
The functions $\psi^{(\nu)}$, for $\nu\in\N^*$, form the family of \emph{polygamma functions}. These functions will reappear in later sections as illustrative examples and concrete applications of the general theory.

As the preceding example illustrates, both $g_{\nu}(x)$ and $\psi^{(\nu)}(x)$ tend to zero as $x\to\infty$, and their rates of decay become increasingly rapid as $\nu$ increases. More precisely, one can easily show that $g_{\nu}$ is $\nu$-times integrable at infinity for $\nu\geq 1$, whereas $\psi^{(\nu)}$ is $(\nu-1)$-times integrable at infinity for $\nu\geq 2$ (see Example~\ref{ex:242-Polyg43}). However, this finer asymptotic behavior is not captured by the fixed value $p=0$ used to characterize the function $\psi^{(\nu)}$ as the principal indefinite sum of $g_{\nu}$.

This observation leads us to focus on principal indefinite sums that vanish at infinity, which are the main objects of study in this paper. We investigate these functions by classifying them according to their rates of decay and introduce, for this purpose, the classes $\cD_{\S}^p$ for negative values of $p$. For instance, we will see that the functions $g_{\nu}$ and $\psi^{(\nu)}$ lie in $\cD_{\S}^{-\nu}$ and $\cD_{\S}^{1-\nu}$, respectively.

We will also establish that the classes $\cD_{\S}^p$, for $p\in\Z$, form a nested sequence:
$$
\cdots ~\subset ~ \cD^{-2}_{\S} ~\subset ~ \cD^{-1}_{\S} ~\subset ~ \cD^0_{\S} ~\subset ~ \cD^1_{\S} ~\subset ~ \cD^2_{\S} ~\subset ~ \cdots{\,}.
$$
Consequently, as we will see, the principal indefinite sums considered here are defined for functions lying in the classes $\cD^p_{\N^*}\cap\cK^0$, with $p\leq -1$, all of which are contained in $\cD^0_{\N^*}\cap\cK^0$.

The paper is organized as follows. Section~2 presents the necessary background and preliminary results. Sections~3 and 4 are devoted to the classes $\cD^{-m}_{\S}$ and, more specifically, to the intersections $\cD^{-m}_{\S}\cap\cK^p$, where $m\in\N^*$ and $p\in\N$, the special case $m=1$ being treated in Section~3. In particular, we characterize the sets $\cD^{-m}_{\S}\cap\cK^0$ in terms of $m$-fold summability and $m$-fold integrability at infinity, and we establish differentiation results for the iterates of the map that assigns to each function its principal indefinite sum vanishing at infinity. In Section~5, we investigate these principal indefinite sums, which are of the form
$$
\Sigma g(x)-\Sigma g(\infty),
$$
where $g$ lies in $\cD^{-1}_{\N^*}\cap\cK^0$. We relate their iterates to repeated principal indefinite sums and examine their differentiability. Finally, Section~6 is devoted to analogues of fundamental properties of the log-gamma function, including Raabe's formula and Gauss' multiplication formula.

Several results in Sections 4--6 have counterparts in N\"orlund's theory of principal solutions, where they are established under differentiability assumptions (see \cite[Chapters~3 and 7]{Nor24} and \cite[Chapter~8]{Mil33}); here we obtain them under the eventual higher order convexity assumptions of \cite{MarZen22}.

Throughout this paper, the terms ``positive'', ``negative'', ``increasing'', and ``decreasing'' are understood in the non-strict sense. We also adopt the following notational convention. For a function $g\colon\R_+\to\R$, the value of its derivative at $x$ is denoted by $Dg(x)$ rather than $(Dg)(x)$. By contrast, when the derivative operator is applied directly to an expression, such as $x^2+x$, we write $D_x(x^2+x)$ rather than $D(x^2+x)$. The same convention applies to all maps acting on functions from $\R_+$ to $\R$ that are considered in this paper, in particular the difference operator $\Delta$, the principal indefinite sum map $\Sigma$, and their iterates.

%------------------------------------------------------------------------------------
\section{Preliminaries}

This section collects several fundamental definitions and results that will be used throughout the paper.

We begin by revisiting the concept of higher-order convexity expressed in terms of divided differences. For background, see for instance \cite[Section 2.2]{MarZen22}, \cite[Chapter~15]{Kuc09}, and the references therein.

\begin{definition}\label{de:pconvpconc}
Let $I$ be any real interval and let $p\geq -1$ be an integer. A function $f\colon I\to\R$ is said to be \emph{convex of order $p$}, or simply \emph{$p$-convex}, if the divided difference of $f$ at any $p+2$ pairwise distinct points $x_0,x_1,\ldots,x_{p+1}$ in $I$ is positive; that is,
$$
f[x_0,x_1,\ldots,x_{p+1}] ~\geq ~ 0.
$$
The function $f\colon I\to\R$ is said to be \emph{concave of order $p$}, or simply \emph{$p$-concave}, if $-f$ is $p$-convex.
\end{definition}

For any real interval $I$ and any integer $p\geq -1$, we let $\cK^p_1(I)$ and $\cK^p_{-1}(I)$ denote the classes of $p$-convex and $p$-concave functions $f\colon I\to\R$, respectively, and we set $\cK^p(I)=\cK^p_1(I)\cup\cK^p_{-1}(I)$. Thus, $\cK^{-1}(I)$, $\cK^0(I)$, and $\cK^1(I)$ consist of the functions on $I$ that have a constant sign, that are monotone, and that are convex or concave, respectively. When $I\subset\R_+$, we also regard these classes, by a slight abuse of notation, as sets of functions $f\colon\R_+\to\R$, by considering the restrictions of $f$ to $I$.

Let $\mathcal{I}$ denote the set of intervals $(a,\infty)$ with $a\geq 0$. The classes of eventually $p$-convex and eventually $p$-concave functions $f\colon\R_+\to\R$ are then
$$
\cK^p_{\pm 1} ~=~ \bigcup_{I\in\mathcal{I}}\,\cK^p_{\pm 1}(I),
$$
and we set $\cK^p=\cK^p_1\cup\cK^p_{-1}$. Finally, for any $p\in\N$ and any $I\in\mathcal{I}$, the sets $\cD^p_{\N^*}\cap\cK^p(I)$ and $\cD^p_{\R_+}\cap\cK^p(I)$ coincide (see \cite[Proposition~4.8]{MarZen22}); we denote this common set by $\cD^p\cap\cK^p(I)$.

Let us now recall two fundamental propositions \cite[Sections 2.2 and 4.2]{MarZen22}, which will be used repeatedly throughout the paper. For any $p\in\N$ and any open real interval $I$, we denote by $\cC^p(I)$ the space of real-valued functions on $I$ that are $p$ times continuously differentiable.

\begin{proposition}\label{prop:ffprime32}
Let $I$ be an open real interval, let $f\colon I\to\R$ be a function, and let $p\in\N$. Then the following assertions hold:
\begin{itemize}
\item We have $\cK^{p+1}(I) \subset \cC^p(I)$.
\item If $I$ is right-unbounded and $f\in\cK^p_1(I)$, then $\Delta f\in\cK^{p-1}_1(I)$.
\item If $f$ is differentiable, then $f\in\cK^p_1(I)$ if and only if $f'\in\cK^{p-1}_1(I)$.
\end{itemize}
\end{proposition}

\begin{proposition}\label{prop:ffprime324}
Let $f\colon\R_+\to\R$ be a function and let $p\in\N$. Then the following assertions hold:
\begin{itemize}
\item If $f\in\cD^{p+1}\cap\cK^{p+1}_1$, then $\Delta f\in\cD^p\cap\cK^p_1$.
\item If $f$ is differentiable, then $f\in\cD^{p+1}\cap\cK^{p+1}_1$ if and only if $f'\in\cD^p\cap\cK^p_1$.
\end{itemize}
\end{proposition}

It is also worth recalling \cite[Proposition 4.7]{MarZen22} that the classes $\cD_{\S}^p$ ($\S\in\{\N^*,\R_+\}$) and $\cK^p$ are nested in opposite directions:
$$
\cD_{\S}^0\,\subset\,\cD_{\S}^1\,\subset\,\cD_{\S}^2\,\subset\,\cdots\, ,\qquad \cK^{-1}\,\supset\,\cK^0 \,\supset\,\cK^1\,\supset\,\cdots\, .
$$

We conclude this section by recalling the fundamental uniqueness and existence results that underlie the concept of \emph{principal indefinite sum}. In these statements, the function $f_n^p[g]\colon\R_+\to\R$ is defined in \eqref{eq:fnpg55}.

\begin{theorem}[Uniqueness]\label{thm:int11}
Let $g$ lie in $\cD^p_{\N^*}$ for some $p\in\N$ and suppose that $f\colon\R_+\to\R$ is a solution to the equation $\Delta f=g$ that lies in $\cK^p$. Then $f$ is uniquely determined (up to an additive constant) by $g$ via the equation
\begin{equation}\label{eq:int11}
f(x) ~=~ f(1)+\lim_{n\to\infty}f^p_n[g](x)\qquad (x>0).
\end{equation}
Furthermore, the convergence in \eqref{eq:int11} is uniform on any bounded subset of\/ $\R_+$.
\end{theorem}

\begin{theorem}[Existence]\label{thm:int21}
Let $g$ lie in $\cD^p\cap\cK^p$ for some $p\in\N$. Then there exists a unique (up to an additive constant) solution $f$ lying in $\cK^p$ to the difference equation $\Delta f=g$. Moreover,
\begin{equation}\label{eq:int21}
f(x) ~=~ f(1)+\lim_{n\to\infty}f^p_n[g](x)\qquad (x>0),
\end{equation}
and $f$ is $p$-convex (resp.\ $p$-concave) on every interval $I\in\mathcal{I}$ on which $g$ is $p$-concave (resp.\ $p$-convex). Furthermore, the convergence in \eqref{eq:int21} is uniform on every bounded subset of\/ $\R_+$.
\end{theorem}

As defined in the introduction, $\Sigma g$ denotes the unique solution $f$ of Theorem~\ref{thm:int21} satisfying $f(1)=0$, or equivalently, the function defined by \eqref{eq:SigmagDef55} and \eqref{eq:fnpg55}. Thus, $\Sigma g$ is the principal indefinite sum of $g$ that vanishes at $1$. Moreover, $\Sigma$ denotes the map that assigns to each function $g$ in
$$
\dom\,\Sigma ~=~ \bigcup_{p\geq 0}(\cD^p\cap\cK^p)
$$
its corresponding principal indefinite sum $\Sigma g$.

%------------------------------------------------------------------------------------
\section{Monotone Functions Integrable at Infinity}

It is clear that if a principal indefinite sum $f(x)=c+\Sigma g(x)$ vanishes at infinity, which we denote by $f(\infty)=0$, then it necessarily takes the form
$$
f(x) ~=~ \Sigma g(x)-\Sigma g(\infty)\qquad (x>0).
$$
Moreover, the sequence
$$
n ~\mapsto ~ g(n) ~=~ \Delta f(n)
$$
must be \emph{summable}, meaning that the series
$$
\sum_{k=1}^{\infty}g(k)
$$
converges. To provide a precise formalization of this behavior, in this section we recall the definition of the set $\cD^{-1}_{\S}$ as given in \cite[Definition 3.14]{MarZen22} and examine some properties of functions lying in $\cD^{-1}_{\S}\cap\cK^0$. In the next section, we extend the definition of the classes $\cD^p_{\S}$ to all negative values of $p$.

%To properly formalize this behavior, as announced in the Introduction, we will extend the definition of the classes $\cD^p_{\S}$ to negative values of $p$ and examine some properties of functions lying in $\cD^p_{\S}\cap\cK^0$. We begin by recalling the definition of the set $\cD^{-1}_{\S}$ as introduced in \cite[Definition 3.14]{MarZen22}.

\begin{definition}\label{de:D-15R23}
For any $\S\in\{\N^*,\R_+\}$, we let $\cD^{-1}_{\S}$ denote the set of functions $f\colon\R_+\to\R$ satisfying the following asymptotic condition: the series
\begin{equation}\label{eq:D-15R23}
\sum_{k=0}^{\infty}f(x+k)
\end{equation}
converges for every $x\in\S$ and tends to zero as $x\to_{\S}\infty$.
\end{definition}

It is important to note that the series \eqref{eq:D-15R23} may converge while its sum does not tend to zero as $x\to\infty$ (see Remark~\ref{rem:CounterEx33} below). Hence, this additional requirement cannot be omitted in the previous definition. However, it is automatically satisfied when $\S=\N^*$, and hence also when $\S=\R_+$ and $f$ lies in $\cK^0$ (use the squeeze theorem).

We also observe that $\cD^{-1}_{\N^*}$ is precisely the set of functions $f\colon\R_+\to\R$ having the asymptotic property that the sequence $n\mapsto f(n)$ is summable.

\begin{example}\label{ex:86xc7}
Consider the function $f\colon\R_+\to\R$ defined by
$$
f(x) ~=~ \Delta_x\,\frac{1}{x} ~=~ -\frac{1}{x(x+1)}\qquad (x>0).
$$
We then have
$$
\sum_{k=0}^{\infty}f(x+k) ~=~ \sum_{k=0}^{\infty}\Delta_x\,\frac{1}{x+k} ~=~ \sum_{k=0}^{\infty}\Delta_k\,\frac{1}{x+k} ~=~ -\frac{1}{x}\qquad (x>0),
$$
and this function tends to zero as $x\to\infty$. Thus, the function $f$ lies in $\cD^{-1}_{\R_+}$.
\end{example}

The set $\cD^p_{\S}$ is now well defined for each integer $p\geq -1$ and each $\S\in\{\N^*,\R_+\}$. Moreover, it is very easy to see that
\begin{equation}\label{eq:Ds0Ds1}
\cD^{-1}_{\S} ~\subset ~ \cD^0_{\S}.
\end{equation}
Indeed, if $f$ lies in $\cD^{-1}_{\S}$, then for each $x\in\S$ we have
$$
f(x) ~=~ F(x)-F(x+1),
$$
where $F(x)$ denotes the series in \eqref{eq:D-15R23}. Hence, $f$ lies in $\cD^0_{\S}$.

We also observe that, for any $f\in\cD^0_{\S}$, the function $\Delta f$ lies in $\cD^{-1}_{\S}$. Indeed, for each $x\in\S$, the sequence $k\mapsto f(x+k)$ converges to $0$, and hence
$$
\sum_{k=0}^{\infty}\Delta f(x+k) ~=~ \sum_{k=0}^{\infty}\Delta_k f(x+k) ~=~ -f(x).
$$

%\begin{remark}\label{rem:CounterEx33}
%Let us give an example of a function $f\colon\R_+\to\R$ for which the series in \eqref{eq:D-15R23} converges for every $x\in\R_+$, although its sum does not tend to zero as $x\to\infty$. Consider the function
%$$
%f(x) ~=~
%\begin{cases}
%0, & \text{if $x\in\N^*$},\\
%1/(\{x\}{\,}x^2), & \text{otherwise},
%\end{cases}
%$$
%where $\{x\}=x-\lfloor x\rfloor$ denotes the fractional part of $x$. Note that $f$ does not have a limit at infinity. Indeed, the sequences $n\mapsto f(n)$ and $n\mapsto f(n+1/n^2)$ converge to $0$ and $1$, respectively. A straightforward calculation also shows that
%$$
%\sum_{k=0}^{\infty}f(x+k) ~=~
%\begin{cases}
%0, & \text{if $x\in\N^*$},\\
%\psi'(x)/\{x\}, & \text{otherwise},
%\end{cases}
%$$
%and the function defined by this series does not converge as $x\to\infty$. Thus, $f$ lies in $\cD^{-1}_{\N^*}\setminus\cD^{-1}_{\R_+}$.
%\end{remark}

\begin{remark}\label{rem:CounterEx33}
Let us give an example of a function $f\colon\R_+\to\R$ for which the series in \eqref{eq:D-15R23} converges for every $x\in\R_+$, although its sum does not tend to zero as $x\to\infty$. Consider the function
$$
f(x) ~=~ F(x)-F(x+1),\qquad\text{where}\quad F(x) ~=~ e^{-x\{x\}}\qquad (x>0),
$$
and where $\{x\}=x-\lfloor x\rfloor$ denotes the fractional part of $x$. That is,
$$
f(x) ~=~ e^{-x\{x\}}(1-e^{-\{x\}}).
$$
For any $x>0$ and $n\in\N$, we have
$$
\sum_{k=0}^{n-1}f(x+k) ~=~ F(x)-F(x+n) ~=~ e^{-x\{x\}}-e^{-(x+n)\{x\}},
$$
and hence
$$
\sum_{k=0}^{\infty}f(x+k) ~=~
\begin{cases}
0, & \text{if $x\in\N^*$},\\
e^{-x\{x\}}, & \text{otherwise}.
\end{cases}
$$
This function does not tend to zero as $x\to\infty$, since its value at $x=n+1/n^2$ tends to $1$ as $n\to\infty$. Thus, $f$ lies in $\cD^{-1}_{\N^*}\setminus\cD^{-1}_{\R_+}$. Note also that $0\leq f(x)\leq\{x\}\,e^{-x\{x\}}\leq 1/(ex)$, so that $f$ even lies in $\cD^0_{\R_+}$.
\end{remark}

We now restrict our attention to the case $\S=\R_+$. To facilitate the analysis of the class $\cD^{-1}_{\R_+}$, we introduce the linear operator $\Phi\colon\cD_{\R_+}^{-1}\to\cD_{\R_+}^0$ defined by
$$
\Phi f(x) ~=~ -\sum_{k=0}^{\infty}f(x+k)\qquad (x>0).
$$
It is straightforward to verify that the following identities hold:
\begin{eqnarray*}
\Phi\Delta ~=~ \mathrm{id} && \text{on $\cD^0_{\R_+}$}{\,},\\
\Delta\Phi ~=~ \mathrm{id} && \text{on $\cD^{-1}_{\R_+}$}{\,}.
\end{eqnarray*}
In particular, $\Phi$ is a bijection from $\cD^{-1}_{\R_+}$ onto $\cD^0_{\R_+}$, and $\Delta$ is the inverse map. This yields the important conclusion that, \emph{for any function $g\in\cD^{-1}_{\R_+}$, the function $f=\Phi g$ is the unique solution lying in $\cD^0_{\R_+}$ to the equation $\Delta f=g$.} (The function $\Phi g$ is precisely what N\"orlund called the principal solution, or \emph{Hauptl\"osung}, of this equation; see \cite[p.~41]{Nor24}.)

Let us now examine the intersection set $\cD^{-1}_{\N^*}\cap\cK^p$. We begin with the following important result; see also \cite[p.~29]{MarZen22} for prior results.

\begin{proposition}\label{prop:2m1DpKpEgEq8}
For any $p\in\N$ and any $I\in\mathcal{I}$, we have
$$
\cD^{-1}_{\N^*}\cap\cK_1^p(I) ~=~ \cD^{-1}_{\R_+}\cap\cK_1^p(I).
$$
Moreover, if $f$ lies in this common set, then $\Phi f$ lies in $\cD^0_{\R_+}\cap\cK_{-1}^p(I)$.
\end{proposition}

\begin{proof}
To see that the equality holds, it suffices to prove that
$$
\cD^{-1}_{\N^*}\cap\cK^0 ~\subset ~\cD^{-1}_{\R_+}.
$$
Let $f$ lie in $\cD^{-1}_{\N^*}\cap\cK^0\subset\cD^0\cap\cK^0$. Then $f$ also lies in $\cD^0_{\R_+}$. Negating $f$ if necessary, we may assume that $f$ lies in $\cD^{-1}_{\N^*}\cap\cK_1^0$, so that $f$ is increasing and negative on $[m,\infty)$ for some $m\in\N^*$. For any $x>0$ and any integer $n\geq m$, we then have
$$
\sum_{k=m}^{n-1}f(\lfloor x\rfloor +k) ~\leq ~ \sum_{k=m}^{n-1}f(x+k) ~\leq ~ \sum_{k=m}^{n-1}f(\lceil x\rceil +k).
$$
Letting $n\to\infty$ shows that the series
$$
\sum_{k=0}^{\infty}f(x+k)
$$
necessarily converges. Consequently,
\begin{eqnarray*}
\sum_{k=0}^{m-1}f(x+k)+\sum_{k=m}^{\infty}f(\lfloor x\rfloor +k)
&\leq & \sum_{k=0}^{\infty}f(x+k)\\
&\leq & \sum_{k=0}^{m-1}f(x+k)+\sum_{k=m}^{\infty}f(\lceil x\rceil +k).
\end{eqnarray*}
Letting $x\to\infty$ and applying the squeeze theorem yields the desired inclusion (since $f\in\cD^{-1}_{\N^*}\cap\cD^0_{\R_+}$).

This observation immediately implies that $\Phi f$ is well defined and lies in $\cD^0_{\R_+}$. Moreover, if $f$ lies in $\cK_1^p(I)$, then, for any $k\in\N$, the function $x\mapsto -f(x+k)$ lies in $\cK^p_{-1}(I)$. Hence $\Phi f$ also lies in $\cK^p_{-1}(I)$, since it is the pointwise limit of functions in $\cK^p_{-1}(I)$.
\end{proof}

In view of Proposition~\ref{prop:2m1DpKpEgEq8}, we will henceforth omit the subscript $\S$ in the notation $\cD^{-1}_{\S}\cap\cK^p$. For instance, we can write
$$
\cD^{-1}\cap\cK^p ~\subset ~ \cD^0\cap\cK^p.
$$ 

Using the classical integral test for convergence, we can easily derive the following characterization of the intersection set $\cD^{-1}\cap\cK^p$ for any $p\in\N$. Since $\cK^p\subset\cK^0$, this characterization can be formulated in terms of $\cK^0$ instead.

\begin{proposition}\label{prop:8cxvy86}
Let $f$ lie in $\cK^0$. Then the following assertions are equivalent:
\begin{itemize}
\item[(i)] $f$ lies in $\cD_{\N^*}^{-1}$ (i.e., the sequence $k\mapsto f(k)$ is summable).
\item[(ii)] $f$ is integrable at infinity, i.e., there exists $A>0$ such that
$$
\int_A^{\infty}|f(t)|{\,}dt ~<~ \infty.
$$
\end{itemize}
Moreover, whenever these equivalent conditions hold,
$$
\sum_{k=0}^{\infty}f(x+k) ~=~ \int_x^{\infty}f(t){\,}dt{\,}+{\,}O(f(x))\qquad\text{as $x\to\infty$}.
$$
\end{proposition}

\begin{proof}
By replacing $f$ with $-f$ if necessary, we may further assume that $f$ is eventually decreasing. Moreover, if either of the stated assertions holds, then $f$ necessarily vanishes at infinity and, consequently, is eventually positive. The equivalence then follows directly from the integral test for convergence.

It remains to prove the final asymptotic statement. For sufficiently large $x$, the eventual positivity and monotonicity of $f$ gives
$$
f(x+k+1) ~\leq ~ \int_{x+k}^{x+k+1}f(t){\,}dt ~\leq ~ f(x+k)\qquad (k\in\N).
$$
Summing over $k\in\N$, we obtain
$$
0 ~\leq ~ \sum_{k=0}^{\infty}f(x+k)-\int_x^{\infty}f(t){\,}dt ~\leq~ f(x).
$$
This completes the proof.
\end{proof}

We also have the following result, which can be regarded as the converse of the second part of Proposition~\ref{prop:2m1DpKpEgEq8} when $p=0$ (see also \cite[Proposition 4.16]{MarZen22}).

\begin{proposition}\label{prop:sa6f575sfa}
If $f$ lies in $\cD^0\cap\cK^0_{-1}(I)$ and is such that $\Delta f$ lies in $\cK^0(I)$ for some $I\in\mathcal{I}$, then $\Delta f$ lies in $\cD^{-1}\cap\cK^0_1(I)$.
\end{proposition}
 
\begin{proof}
Since $f$ is decreasing on $I$, $\Delta f$ must be negative on $I$. But since $\Delta f$ also lies in $\cD^0\cap\cK^0(I)$, it must be increasing to zero on $I$. On the other hand, we know that $\Delta f$ lies in $\cD^{-1}_{\S}$ whenever $f$ lies in $\cD^0_{\S}$.
\end{proof}

\begin{remark}\label{rem:as8df6}
The assumption that $\Delta f$ lies in $\cK^0(I)$ cannot be dropped in the statement of Proposition~\ref{prop:sa6f575sfa}. Indeed, if a function $f$ lies in $\cD^0\cap\cK^0$, then its difference $\Delta f$ need not lie in $\cK^0$. See, e.g., \cite[Remark 4.17]{MarZen22}.
\end{remark}

When the function $f$ is assumed to be differentiable, we also have the following result. For a related earlier result, see \cite[Proposition 4.16]{MarZen22}.

\begin{proposition}\label{prop:sa6f575sfb}
Let $f$ lie in $\cK^1(I)$ for some $I\in\mathcal{I}$ and suppose that $f'$ exists on $I$ (which implies that $f'$ lies in $\cK^0(I)$). Then the following two assertions are equivalent:
\begin{enumerate}
\item[(i)] $f(\infty)$ is finite and the function $f-f(\infty)$ lies in $\cD^0\cap\cK^0_{-1}(I)$.
\item[(ii)] $f'$ lies in $\cD^{-1}\cap\cK^0_1(I)$.
\end{enumerate}
Moreover, if either of these assertions holds, then
\begin{equation}\label{eq:sa6f575sfbe}
f(x)-f(\infty) ~=~ -\int_x^{\infty}f'(t){\,}dt\qquad (x\in I).
\end{equation}
\end{proposition}

\begin{proof}
Since $f'$ lies in $\cK^0(I)$, it is locally bounded on $I$, and hence the fundamental theorem of calculus applies on every compact interval contained in $I$. In particular, we have
$$
\int_x^yf'(t){\,}dt ~=~ f(y)-f(x)\qquad (x,y\in I).
$$
If $f(\infty)$ is finite, then letting $y\to\infty$ shows that the improper integral $\int_x^{\infty}f'(t){\,}dt$ converges and that Eq.~\eqref{eq:sa6f575sfbe} holds. If assertion (ii) holds, then $f'$ is integrable at infinity by Proposition~\ref{prop:8cxvy86}, and the same identity shows that $f(\infty)$ is finite; Eq.~\eqref{eq:sa6f575sfbe} then holds as well.

Let us first show that (i) implies (ii). If assertion (i) holds, then the improper integral $\int_x^{\infty}f'(t){\,}dt$ converges by Eq.~\eqref{eq:sa6f575sfbe}. Since $f'$ is monotone on $I$, it eventually has a constant sign, and hence it is integrable at infinity. By Proposition~\ref{prop:8cxvy86}, $f'$ lies in $\cD^{-1}\cap\cK^0(I)$; in particular, $f'(t)\to 0$ as $t\to\infty$. Moreover, $f'$ is negative on $I$, since $f$ is decreasing on $I$. Being monotone, negative, and vanishing at infinity, $f'$ must be increasing on $I$. Hence $f'$ lies in $\cK^0_1(I)$.

Let us now show that (ii) implies (i). If assertion (ii) holds, then $f(\infty)$ is finite, as shown above. Moreover, $f'$ is increasing on $I$ and tends to zero at infinity, and hence it is negative on $I$. Thus $f$ is decreasing on $I$, and $f-f(\infty)$ lies in $\cD^0\cap\cK^0_{-1}(I)$.
\end{proof}

We conclude this section with the following result, which shows that the tail of the series in \eqref{eq:D-15R23} is controlled uniformly on $\R_+$ whenever $f$ lies in $\cD^{-1}_{\R_+}$.

\begin{proposition}\label{prop:765yc}
If $f$ lies in $\cD^{-1}_{\R_+}$, then the series in \eqref{eq:D-15R23} converges uniformly on $\R_+$. In particular, $\Phi f$ is continuous whenever $f$ is continuous.
\end{proposition}

\begin{proof}
For any $n\in\N^*$, we have
$$
\sup_{x\in\R_+}~\Big|\sum_{k=n}^{\infty}f(x+k)\Big| ~=~ \sup_{x\in\R_+}~|\Phi f(x+n)| ~=~ \sup_{t>n}~|\Phi f(t)|{\,},
$$
and this latter quantity tends to zero as $n\to\infty$. Consequently, the series in \eqref{eq:D-15R23} converges uniformly on $\R_+$.
\end{proof}

%------------------------------------------------------------------------------------
\section{Generalization and Higher-Order Integrability}

In this section, we investigate how the set $\cD_{\S}^p$ can be extended to negative values of $p$. To this end, for any $m\in\N^*$ and any $\S\in\{\N^*,\R_+\}$, we define and study the set $\cD^{-m}_{\S}$ in a way that is consistent with the definition of the set $\cD^{-1}_{\S}$ introduced in Definition~\ref{de:D-15R23}. This will provide a complete definition of the sets $\cD^p_{\S}$ for all integers $p\in\Z$.

\begin{definition}\label{de:333-Dppneg5}
For any $m\in\N^*$ and any $\S\in\{\N^*,\R_+\}$, we let $\cD^{-m}_{\S}$ denote the set of functions $f\colon\R_+\to\R$ having the asymptotic property that the $m$-fold series
\begin{equation}\label{eq:Phim44}
\sum_{k_1=0}^{\infty}\cdots\sum_{k_m=0}^{\infty}f(x+k_1+\cdots +k_m),
\end{equation}
understood as an iterated series, converges for each $x\in\S$ and tends to zero as $x\to_{\S}\infty$. 
\end{definition}

Based on this definition, it is clear that $\cD^{-m}_{\S}$ reduces to the set $\cD^{-1}_{\S}$ when $m=1$. Thus, this new definition generalizes Definition~\ref{de:D-15R23}. As before, the requirement that the series in \eqref{eq:Phim44} vanishes at infinity cannot be omitted. However, this condition is automatically satisfied when $\S=\N^*$, and hence also when $\S=\R_+$ and $f\in\cK^0$.

Let us now explore some basic properties of these newly introduced sets (the rationale behind Definition~\ref{de:333-Dppneg5} is discussed in Remark~\ref{rem:CauchyDiscrete} below). We will begin with the following proposition, which generalizes some properties established in the previous section.

\begin{proposition}\label{prop:8sf6adfs}
For any $m\in\N$ and any $\S\in\{\N^*,\R_+\}$, the following assertions hold:
\begin{enumerate}
\item[(a)] We have $\cD^{-(m+1)}_{\S}\subset\cD^{-m}_{\S}$.
\item[(b)] If $f\in\cD^{-m}_{\S}$, then $\Delta f\in\cD^{-(m+1)}_{\S}$.
\item[(c)] We have $f\in\cD^{-(m+1)}_{\R_+}$ if and only if $\,\Phi f\in\cD^{-m}_{\R_+}$.
\item[(d)] We have $\Phi^m\Delta^m = \mathrm{id}$ on $\cD^0_{\R_+}$.
\item[(e)] We have $\Delta^m\Phi^m = \mathrm{id}$ on $\cD^{-m}_{\R_+}$.
\end{enumerate}
\end{proposition}

\begin{proof}
(a) Let $F_m(x)$ denote the $m$-fold series in \eqref{eq:Phim44}, with the convention $F_0=f$. We then have
$$
F_{m+1}(x) ~=~ \sum_{k=0}^{\infty}F_m(x+k),
$$
and hence, for each $x\in\S$,
$$
F_m(x) ~=~ F_{m+1}(x)-F_{m+1}(x+1),
$$
so that $F_m$ vanishes at infinity whenever $F_{m+1}$ does.

(b) Let $x\in\S$. Since $x+1\in\S$, subtracting term by term the convergent $m$-fold series $F_m(x+1)$ and $F_m(x)$ shows that the $m$-fold series associated with $\Delta f$ converges at $x$ and equals $\Delta F_m(x)$. Since $F_m(x+n)\to 0$ as $n\to\infty$, it follows that
$$
\sum_{k=0}^{\infty}\Delta F_m(x+k) ~=~ -F_m(x)\qquad (x\in\S),
$$
which tends to zero as $x\to_{\S}\infty$. Hence $\Delta f\in\cD^{-(m+1)}_{\S}$.

(c) If either condition holds, then $f\in\cD^{-1}_{\R_+}$ (by (a) in the first case, and because $\Phi f$ must be defined in the second case). By definition of the iterated series, the $m$-fold series \eqref{eq:Phim44} associated with $\Phi f$ is then the negative of the $(m+1)$-fold series associated with $f$. Hence both conditions are equivalent.

(d) The result clearly holds for $m=0$, and we have seen in the previous section that it also holds for $m=1$. The general case follows by induction, using assertion (b) and the recurrence
$$
\Phi^{m+1}\Delta^{m+1} ~=~ \Phi^m(\Phi\Delta)\Delta^m.
$$

(e) We proceed as in the proof of (d), using assertion (c).
\end{proof}

The following example provides a straightforward generalization of Example~\ref{ex:86xc7}.

\begin{example}\label{ex:87saf65}
For any $m\in\N$, consider the function $f\colon\R_+\to\R$ defined by
$$
f(x) ~=~ \Delta^m_x\,\frac{1}{x} \qquad (x>0).
$$
By Proposition~\ref{prop:8sf6adfs}(b), we have $f\in\cD^{-m}_{\R_+}$. On the other hand, using the notation of falling factorial powers, we obtain (see \cite[p.~188]{GraKnuPat94})
$$
f(x) ~=~ \Delta^m_x (x-1)^{\underline{-1}} ~=~ (-1)^m m!\, (x-1)^{\underline{-m-1}} \qquad (x>0).
$$
This yields the following factorized representation:
$$
f(x) ~=~ (-1)^m\,\frac{m!}{x(x+1)\,\cdots\, (x+m)} \qquad (x>0).\qedhere
$$
\end{example}

Proposition~\ref{prop:8sf6adfs} shows that $\cD^{-m}_{\R_+}$ is precisely the set of functions $f$ for which $\Phi^mf$ is well defined, and that $\Phi^m$ is a bijection from $\cD^{-m}_{\R_+}$ onto $\cD^0_{\R_+}$, with inverse $\Delta^m$. In particular, \emph{for any function $g\in\cD^{-m}_{\R_+}$, with $m\in\N^*$, the function $f=\Phi^mg$ is the unique solution lying in $\cD^0_{\R_+}$ to the equation $\Delta^mf=g$.}

Before proceeding further, we present a lemma that provides a useful alternative representation of the $m$-fold series given in \eqref{eq:Phim44} whenever the function $f$ eventually has a constant sign.

\begin{lemma}\label{lemma:346-tecSum6}
Let $m\in\N^*$ and let $f\colon\R_+\to\R$ be a function lying in $\cK^{-1}$. Then the following identity holds, in the sense that whenever one side converges, so does the other, and the two sums are equal:
$$
\sum_{k_1=0}^{\infty}\,\cdots\,\sum_{k_m=0}^{\infty}f(x+k_1+\cdots +k_m) ~=~ \sum_{k=0}^{\infty}\tchoose{m-1+k}{m-1}{\,}f(x+k)\qquad (x>0).
$$
\end{lemma}

\begin{proof}
Since the function $f$ eventually has a constant sign, whenever one of the two series converges, its corresponding tail converges absolutely. Hence the terms may be regrouped. The stated identity then follows immediately from the stars-and-bars formula:
$$
\#\big\{(k_1,\ldots,k_m)\in\N^m:k_1+\cdots +k_m=k\big\} ~=~ \tchoose{m-1+k}{m-1}.
$$
This completes the proof.
\end{proof}

Applying Lemma~\ref{lemma:346-tecSum6} to a function $f\in\cD_{\R_+}^{-m}\cap\cK^{-1}$, where $m\in\N^*$, we obtain
\begin{equation}\label{eq:8S56SDs}
\Phi^mf(x) ~=~ (-1)^m\,\sum_{k=0}^{\infty}\tchoose{m-1+k}{m-1}\, f(x+k)\qquad (x>0).
\end{equation}

Let us now examine the intersection set $\cD^{-m}_{\N^*}\cap\cK^p$. We begin with the following result, which shows that the second series in Lemma~\ref{lemma:346-tecSum6} converges uniformly on $\R_+$ as soon as $f$ lies in $\cD^{-m}_{\N^*}\cap\cK^0$.

\begin{proposition}\label{prop:dfd789}
Let $m\in\N^*$ and let $f\in\cD^{-m}_{\N^*}\cap\cK^0$. Then the series
\begin{equation}\label{eq:unifSer7}
\sum_{k=0}^{\infty}\tchoose{m-1+k}{m-1}{\,}f(x+k)
\end{equation}
converges uniformly on $\R_+$.
\end{proposition}

\begin{proof}
For $k\in\N$, set $w_k=\tchoose{m-1+k}{m-1}$. By Proposition~\ref{prop:8sf6adfs}(a) and \eqref{eq:Ds0Ds1}, $f$ lies in $\cD^0_{\N^*}$, and since $f$ is eventually monotone, it vanishes at infinity. Replacing $f$ by $-f$ if necessary, we may assume that $f$ is eventually decreasing, and hence eventually positive. Thus, there exists $N\in\N^*$ such that, for every $x>0$ and every $k\geq N$,
$$
0 ~\leq ~ w_k{\,}f(x+k) ~\leq ~ M_k ~=~ w_k{\,}f(k).
$$
By Lemma~\ref{lemma:346-tecSum6} (with $x=1$), the series $\sum_{k}w_k{\,}f(k+1)$ converges. Since
$$
\textstyle{w_k ~=~ \frac{k+1}{k+m}{\,}w_{k+1} ~\geq ~ \frac{1}{m}{\,}w_{k+1},}
$$
we have $M_{k+1}\leq m{\,}w_k{\,}f(k+1)$ for every $k\geq N$, and hence the sequence $k\mapsto M_k$ is summable. The Weierstrass $M$-test then shows that the series \eqref{eq:unifSer7} converges uniformly on $\R_+$.
\end{proof}

\begin{proposition}\label{prop:2m1DpKpEgEq8m}
For any $m,p\in\N$ and any $I\in\mathcal{I}$, we have
$$
\cD^{-m}_{\R_+}\cap\cK_1^p(I) ~=~ \cD^{-m}_{\N^*}\cap\cK_1^p(I).
$$
Moreover, if $f$ belongs to this common set, then, for each $k=0,\ldots,m$, we have
$$
\Phi^kf ~\in ~\cD^{k-m}_{\R_+}\cap\cK_{(-1)^k}^p(I).
$$
\end{proposition}

\begin{proof}
The inclusion $\subset$ is trivial. Conversely, let $f\in\cD^{-m}_{\N^*}\cap\cK_1^p(I)$. Since $f$ lies in $\cK^0$, it vanishes at infinity (see the proof of Proposition~\ref{prop:dfd789}); this settles the case $m=0$. Assume $m\geq 1$. By Proposition~\ref{prop:dfd789} and Lemma~\ref{lemma:346-tecSum6}, the $m$-fold series \eqref{eq:Phim44} converges for every $x>0$ and coincides with the series \eqref{eq:unifSer7}. Each term of the latter series tends to zero as $x\to\infty$, and the convergence is uniform on $\R_+$; hence its sum tends to zero as $x\to\infty$. Thus $f\in\cD^{-m}_{\R_+}$.

We now prove the second part by induction on $k$. The case $k=0$ is trivial. Suppose that $\Phi^kf\in\cD^{k-m}_{\R_+}\cap\cK^p_{(-1)^k}(I)$ for some $k<m$. Then $(-1)^k\Phi^kf$ lies in $\cD^{-1}_{\R_+}\cap\cK^p_1(I)$ by Proposition~\ref{prop:8sf6adfs}(a), and Proposition~\ref{prop:2m1DpKpEgEq8} shows that $\Phi^{k+1}f$ lies in $\cK^p_{(-1)^{k+1}}(I)$. Moreover, $\Phi^{k+1}f$ lies in $\cD^{k+1-m}_{\R_+}$ by Proposition~\ref{prop:8sf6adfs}(c).
\end{proof}

In view of Proposition~\ref{prop:2m1DpKpEgEq8m}, we will henceforth omit the subscript $\S$ in the notation $\cD^{-m}_{\S}\cap\cK^p$. In particular, if $f\in\cD^{-m}\cap\cK^0$, then, by Proposition~\ref{prop:dfd789}, the series in \eqref{eq:8S56SDs} defining $\Phi^mf$ converges uniformly on $\R_+$.

The following result characterizes the set $\cD^{-m}\cap\cK^0$ for arbitrary $m\in\N^*$, generalizing Proposition~\ref{prop:8cxvy86}. It shows that this set consists precisely of those functions in $\cK^0$ that are $m$-times integrable at infinity, or, equivalently, whose restrictions to $\N^*$ are $m$-times summable.

\begin{proposition}\label{prop:8cxvy86g}
Let $f$ lie in $\cK^0$ and let $m\in\N^*$. Then the following assertions are equivalent:
\begin{itemize}
\item[(i)] $f$ lies in $\cD_{\N^*}^{-m}$.
\item[(ii)] For some (equivalently, every) $x>0$, the series
$$
\sum_{k=0}^{\infty}k^{m-1}f(x+k)
$$
converges.
\item[(iii)] $f$ is integrable at infinity with respect to the measure $t^{m-1}\, dt$, i.e., there exists $A>0$ such that
$$
\int_A^{\infty}t^{m-1}\, |f(t)|{\,}dt ~<~ \infty.
$$
\item[(iv)] $f$ is $m$-times integrable at infinity, i.e., there exists $A>0$ such that
$$
\int_A^{\infty}\int_{t_1}^{\infty}\cdots\int_{t_{m-1}}^{\infty}|f(t_m)|{\,}dt_m{\,}dt_{m-1}\,\cdots{\,}dt_1~<~\infty.
$$
\end{itemize}
\end{proposition}

\begin{proof}
After possibly replacing $f$ by $-f$, we may assume that $f$ is eventually decreasing. Moreover, if either of the stated assertions holds, then $f$ necessarily vanishes at infinity and, consequently, is eventually positive.

Let us now establish the equivalence of (i), (ii), and (iii). If (i) holds, then, for any $x>0$, the series
\begin{equation}\label{eq:eqSe55}
\sum_{k=0}^{\infty}\tchoose{m-1+k}{m-1}\, f(x+k)
\end{equation}
converges in view of Proposition~\ref{prop:dfd789}. Since
\begin{equation}\label{eq:eqSe5532}
\tchoose{m-1+k}{m-1} ~\asymp ~ k^{m-1}\qquad\text{as $k\to\infty$},
\end{equation}
it follows that (ii) holds.

Now, fix $x$ sufficiently large and let $k\in\N$. For $t\in [x+k,x+k+1]$, we have
$$
f(x+k+1)~\leq ~f(t)~\leq ~f(x+k)
$$
and
$$
(x+k)^{m-1}~\leq ~t^{m-1}\leq ~(x+k+1)^{m-1}.
$$
Therefore,
$$
(x+k)^{m-1} f(x+k+1) ~\leq ~\int_{x+k}^{x+k+1}t^{m-1}f(t)\, dt ~\leq ~(x+k+1)^{m-1} f(x+k).
$$
Summing over $k$ yields
$$
\sum_{k=0}^{\infty}(x+k)^{m-1} f(x+k+1) ~\leq ~\int_x^{\infty}t^{m-1}f(t)\, dt ~\leq ~\sum_{k=0}^{\infty}(x+k+1)^{m-1} f(x+k).
$$
Since $x$ is fixed,
$$
x+k+1 ~\sim ~ x+k ~\sim ~ k\qquad\text{as $k\to\infty$}.
$$
Consequently, a simple change of index shows that the integral in the middle of the above inequality converges if and only if the series in (ii) converges. Moreover, the series in (ii) converges for some $x>0$ if and only if it converges for every $x>0$: indeed, since $f$ is eventually decreasing, we have
$$
f(x+k+1) ~\leq ~ f(y+k) ~\leq ~ f(x+k)
$$
for any $y\in [x,x+1]$ and all sufficiently large $k$, and, for any fixed $n\in\N$, we have $(k+n)^{m-1}\sim k^{m-1}$ as $k\to\infty$. This establishes the equivalence of (ii) and (iii).

If (ii) holds, then the series in \eqref{eq:eqSe55} converges for every $x>0$, since $f$ is eventually positive and \eqref{eq:eqSe5532} holds. By Lemma~\ref{lemma:346-tecSum6}, the $m$-fold series \eqref{eq:Phim44} then converges for every $x\in\N^*$, and that series automatically tends to zero as $x\to_{\N^*}\infty$ (see the comment following Definition~\ref{de:333-Dppneg5}). Hence (i) holds.

Finally, by the Cauchy formula for repeated integration (which follows from Tonelli's theorem), the $m$-fold tail integral in (iv) reduces to
$$
\frac{1}{(m-1)!}\,\int_A^{\infty}(t-A)^{m-1}\,|f(t)|{\,}dt.
$$
Since $(t-A)^{m-1}\sim t^{m-1}$ as $t\to\infty$, this establishes the equivalence of (iii) and (iv).
\end{proof}

\begin{remark}\label{rem:CauchyDiscrete}
Lemma~\ref{lemma:346-tecSum6} can be regarded as a discrete analogue of the Cauchy formula for repeated integration used in the proof of Proposition~\ref{prop:8cxvy86g}. Indeed, for any $m\in\N^*$, the $m$-fold tail integral of $f$ reduces to
$$
\frac{1}{(m-1)!}\int_x^{\infty}(t-x)^{m-1}f(t){\,}dt,
$$
whereas the $m$-fold series~\eqref{eq:Phim44} reduces to
$$
\sum_{k=0}^{\infty}\tchoose{m-1+k}{m-1}{\,}f(x+k) ~=~ \sum_{k=0}^{\infty}\frac{(k+1)^{\overline{m-1}}}{(m-1)!}{\,}f(x+k),
$$
where $(k+1)^{\overline{m-1}}=(k+1)(k+2)\cdots(k+m-1)$ is a rising factorial power. The kernel $(t-x)^{m-1}/(m-1)!$ is thus replaced by its discrete counterpart $(k+1)^{\overline{m-1}}/(m-1)!$, and $-\Phi$ plays the role of the tail integral operator $f\mapsto\int_x^{\infty}f(t){\,}dt$. This explains the rationale behind Definition~\ref{de:333-Dppneg5}: the condition $f\in\cD^{-m}_{\S}$ is the discrete counterpart of $m$-fold integrability at infinity, and Proposition~\ref{prop:8cxvy86g} shows that the two notions coincide on $\cK^0$. A similar binomial kernel appears in the classical theory of repeated summation (see \cite[Section~8.12]{Mil33}) and in the discrete analog of Cauchy's formula for repeated principal indefinite sums established in \cite[Section~7]{LamMar}.
\end{remark}

The following corollary is particularly interesting, as it provides a natural sufficient condition and a complementary necessary condition for a function to belong to $\cD^{-m}\cap\cK^0$.

\begin{corollary}\label{cor:8asffds}
Let $f$ lie in $\cK^0$ and let $m\in\N$. Then the following assertions hold:
\begin{itemize}
\item[(a)] If $f(x)=O(x^{-s})$ as $x\to\infty$ for some $s>m$, then $f$ lies in $\cD^{-m}_{\R_+}$.
\item[(b)] If $f$ lies in $\cD^{-m}_{\R_+}$, then $f(x)=o(x^{-m})$ as $x\to\infty$.
\end{itemize}
\end{corollary}

\begin{proof}
We may assume that $f$ is eventually decreasing. Moreover, under the assumption of either assertion, $f$ necessarily vanishes at infinity and, consequently, is eventually positive. We may also assume that $m\geq 1$.

We first prove assertion (a). There exist constants $A,C>0$ such that $f(t)\leq C{\,}t^{-s}$ for all $t\geq A$. Thus, for every $x\geq A$,
$$
\int_x^{\infty}t^{m-1}f(t)\, dt ~\leq ~ C\int_x^{\infty}t^{m-1-s}\, dt.
$$
Since $s>m$, the integral on the right converges. The desired conclusion follows from Propositions~\ref{prop:2m1DpKpEgEq8m} and \ref{prop:8cxvy86g}.

We now prove assertion (b). For all sufficiently large $x$,
\begin{eqnarray*}
\int_x^{\infty}t^{m-1}f(t)\, dt &\geq & \int_x^{2x}t^{m-1}f(t)\, dt\\
&\geq & x^{m-1}f(2x)(2x-x) ~=~ x^mf(2x).
\end{eqnarray*}
Using Propositions~\ref{prop:2m1DpKpEgEq8m} and \ref{prop:8cxvy86g} again, it follows that $x^mf(x)\to 0$ as $x\to\infty$.
\end{proof} 

\begin{remark}
For any $k,m\in\N^*$, the function $f_k\in\cK^0$ defined by
$$
f_k(x) ~=~ \frac{1}{x^m\, (\ln(x+1))^k}\qquad (x>0),
$$
satisfies $f_k(x)=o(x^{-m})$ as $x\to\infty$. Nevertheless, $f_1$ does not lie in $\cD^{-m}_{\R_+}$, since $x^{m-1}f_1(x)$ is not integrable at infinity. This shows that the necessary condition in Corollary~\ref{cor:8asffds}(b) is not sufficient. On the other hand, $f_2$ lies in $\cD^{-m}\cap\cK^0$, although $f_2(x)\notin O(x^{-m-\epsilon})$ for every $\epsilon>0$. Thus, the necessary condition in Corollary~\ref{cor:8asffds}(b) cannot be strengthened by requiring a faster rate of decay on the power scale.

Note also that the condition $s>m$ in Corollary~\ref{cor:8asffds}(a) cannot be relaxed to $s\geq m$, as the function $x\mapsto x^{-m}$ shows.
\end{remark}

The following result generalizes Proposition~\ref{prop:sa6f575sfa}. We omit the proof, as it follows from the same argument.

\begin{proposition}\label{prop:sa6f575sfam}
Let $m\in\N$. If $f$ lies in $\cD^{-m}\cap\cK^0_{-1}(I)$ and is such that $\Delta f$ lies in $\cK^0(I)$ for some $I\in\mathcal{I}$, then $\Delta f$ lies in $\cD^{-(m+1)}\cap\cK^0_1(I)$.
\end{proposition}
 
We now offer a generalization of Proposition~\ref{prop:sa6f575sfb}, followed by an important corollary concerning the differentiability of the function $\Phi^m f$.

\begin{proposition}\label{prop:sa6f575sfbm}
Let $f$ lie in $\cK^1(I)$ for some $I\in\mathcal{I}$, and suppose that $f'$ exists on $I$ (which implies that $f'$ lies in $\cK^0(I)$). Then, for any $m\in\N$, the following assertions are equivalent:
\begin{enumerate}
\item[(i)] $f(\infty)$ is finite and the function $f-f(\infty)$ lies in $\cD^{-m}\cap\cK^0_{-1}(I)$.
\item[(ii)] $f'$ lies in $\cD^{-(m+1)}\cap\cK^0_1(I)$.
\end{enumerate}
Moreover, if either of these assertions holds, then
\begin{equation}\label{eq:sa6f575sfbem}
f(x)-f(\infty) ~=~ -\int_x^{\infty}f'(t){\,}dt\qquad (x\in I).
\end{equation}
\end{proposition}

\begin{proof}
The case $m=0$ follows directly from Proposition~\ref{prop:sa6f575sfb}, so we may assume that $m\geq 1$. If either of the stated assertions holds, Proposition~\ref{prop:sa6f575sfb} applies immediately. In particular, $f(\infty)$ is finite, and the identity \eqref{eq:sa6f575sfbem} holds. It therefore remains to prove that
$$
f-f(\infty)\in\cD_{\N^*}^{-m}\quad\iff\quad f'\in\cD_{\N^*}^{-(m+1)}.
$$

By Proposition~\ref{prop:8cxvy86g}, this is equivalent to showing that, for sufficiently large $A\in I$,
$$
\int_A^{\infty}t^{m-1}{\,}|f(t)-f(\infty)|{\,}dt~<~\infty\quad\iff\quad\int_A^{\infty}t^m{\,}|f'(t)|{\,}dt ~<~\infty.
$$
By Proposition~\ref{prop:sa6f575sfb}, $f$ is decreasing on $I$ under either assertion, so that $f'\leq 0$ and $f-f(\infty)\geq 0$ on $I$. We then have
\begin{eqnarray*}
\lefteqn{\int_A^{\infty}x^{m-1}(f(x)-f(\infty))\, dx ~=~ -\int_A^{\infty}x^{m-1}\int_x^{\infty}f'(t){\,}dt{\,}dx}\\
&=& -\int_A^{\infty}f'(t)\int_A^tx^{m-1}{\,}dx{\,}dt ~=~ -\frac{1}{m}\int_A^{\infty}(t^m-A^m){\,}f'(t){\,}dt,
\end{eqnarray*}
where Tonelli's theorem justifies the interchange of the order of integration, the identity being valid in $[0,\infty]$. Since $f'$ is bounded on $[A,2A]$ and $t^m-A^m\sim t^m$ as $t\to\infty$, this proves the desired equivalence.
\end{proof}

\begin{corollary}\label{cor:sa6f575sfbm}
Let $f$ lie in $\cD^{-m}\cap\cK^0_{-1}(I)\cap\cK^1(I)$, where $m\in\N$ and $I\in\mathcal{I}$. Assume that $f'$ exists on $\R_+$. Then, for every $k=0,\ldots,m$, the function $\Phi^k f$ is differentiable and lies in $\cD^{k-m}\cap\cK^0_{(-1)^{k+1}}(I)$. Moreover,
$$
(\Phi^k f)' ~=~ \Phi^k f'\qquad\text{on $\R_+$},
$$
and this derivative lies in $\cD^{k-m-1}\cap\cK^0_{(-1)^k}(I)$.
\end{corollary}

\begin{proof}
Under the stated assumptions, Proposition~\ref{prop:sa6f575sfbm} implies that the function $f'$ lies in $\cD^{-(m+1)}\cap\cK^0_1(I)$. Proposition~\ref{prop:2m1DpKpEgEq8m}, applied to $-f$ and $f'$, then shows that the functions $\Phi^k f$ and $\Phi^k f'$ lie in their respective claimed classes. Finally, let $k\in\{1,\ldots,m\}$. By \eqref{eq:8S56SDs}, $(-1)^k\Phi^kf$ and $(-1)^k\Phi^kf'$ are given by the series
$$
\sum_{j\geq 0}\tchoose{k-1+j}{k-1}\, f(x+j)
$$
and by its termwise derivative, respectively. Since $f'\in\cD^{-(m+1)}\cap\cK^0\subset\cD^{-k}\cap\cK^0$, the latter series converges uniformly on $\R_+$ by Proposition~\ref{prop:dfd789}. Hence, by the classical theorem on termwise differentiation of series, $\Phi^kf$ is differentiable on $\R_+$ and $(\Phi^kf)'=\Phi^kf'$.
\end{proof}

\begin{remark}
In Corollary~\ref{cor:sa6f575sfbm}, the assumption that $f'$ exists on $\R_+$ can be weakened to the existence of $f'$ on some interval $J\in\mathcal{I}$ containing $I$. Indeed, the proof still applies if $f'$ is extended arbitrarily (e.g., by zero) to $\R_+\setminus J$. Then $\Phi^kf$ is differentiable on $J$ and $(\Phi^kf)'=\Phi^kf'$ on $J$, where, for $x\in J$, the right-hand side is given by the series \eqref{eq:8S56SDs}, which only involves values of $f'$ on $J$. A similar remark applies to Corollary~\ref{cor:sa6f575sfbm2}.
\end{remark}

Proposition~\ref{prop:sa6f575sfbm} and its corollary admit the following straightforward extension to higher-order derivatives.

\begin{proposition}\label{prop:sa6f575sfbm2}
Let $f$ lie in $\bigcap_{k=1}^r\cK^k(I)$ for some $r\in\N^*$ and some $I\in\mathcal{I}$, and suppose that $f^{(r)}$ exists on $I$ (which implies that $f^{(r)}$ lies in $\cK^0(I)$). Then, for any $m\in\N$, the following assertions are equivalent:
\begin{enumerate}
\item[(i)] $f(\infty)$ is finite and the function $f-f(\infty)$ lies in $\cD^{-m}\cap\cK^0_{-1}(I)$.
\item[(ii)] $f^{(r)}$ lies in $\cD^{-(m+r)}\cap\cK^0_{(-1)^{r+1}}(I)$ and $f^{(k)}(\infty)=0$ for $k=1,\ldots,r-1$.
\end{enumerate}
Moreover, if either of these assertions holds, then
\begin{equation}\label{eq:sa6f575sfbem12}
(-1)^kf^{(k)}\in\cD^{-(m+k)}\cap\cK^0_{-1}(I)\qquad (k=1,\ldots,r),
\end{equation}
and
\begin{equation}\label{eq:sa6f575sfbem2}
f(x)-f(\infty) ~=~ \frac{(-1)^r}{(r-1)!}\int_x^{\infty}(t-x)^{r-1}\, f^{(r)}(t){\,}dt\qquad (x\in I).
\end{equation}
\end{proposition}

\begin{proof}
Let $g_k=(-1)^kf^{(k)}$ for $k=0,\ldots,r$. For $k<r$, we have $g'_k=-g_{k+1}$ and, since $f$ lies in $\cK^{k+1}(I)$,
Proposition~\ref{prop:ffprime32} gives $g_k\in\cK^1(I)$. Let $m\in\N$. Applying Proposition~\ref{prop:sa6f575sfbm} to $g_k$, with $m+k$ in place of $m$, yields the equivalence:
$$
\displaylines
{
g_k(\infty)~\text{is finite and}~g_k-g_k(\infty)\in\cD^{-(m+k)}\cap\cK^0_{-1}(I)\cr
\Updownarrow\cr
g_{k+1}\in\cD^{-(m+k+1)}\cap\cK^0_{-1}(I).
}
$$
Applying this equivalence successively for $k=0,\ldots,r-1$ establishes the equivalence of (i) and (ii), together with \eqref{eq:sa6f575sfbem12}.

Finally, Proposition~\ref{prop:sa6f575sfbm} gives
$$
g_0(x)-g_0(\infty) ~=~ \int_x^{\infty}g_1(t){\,}dt
$$
and
$$
g_k(x)~=~ \int_x^{\infty}g_{k+1}(t){\,}dt\qquad (k=1,\ldots,r-1).
$$
The functions $g_k$ ($k=1,\ldots,r$) decrease to zero on $I$ and hence are positive on $I$. Iterating the integrals and applying Tonelli's theorem yields \eqref{eq:sa6f575sfbem2}.
\end{proof}

\begin{corollary}\label{cor:sa6f575sfbm2}
Let $f$ lie in $\cD^{-m}\cap\cK^0_{-1}(I)\cap\bigcap_{k=1}^r\cK^k(I)$, where $m\in\N$, $r\in\N^*$, and $I\in\mathcal{I}$. Assume that $f^{(r)}$ exists on $\R_+$. Then, for every $k=0,\ldots,m$, the function $\Phi^k f$ is $r$ times differentiable and lies in $\cD^{k-m}\cap\cK^0_{(-1)^{k+1}}(I)$. Moreover,
$$
(\Phi^k f)^{(r)} ~=~ \Phi^k f^{(r)}\qquad\text{on $\R_+$},
$$
and this derivative lies in $\cD^{k-m-r}\cap\cK^0_{(-1)^{k+r-1}}(I)$.
\end{corollary}

\begin{proof}
We proceed by induction on $r$, the case $r=1$ being Corollary~\ref{cor:sa6f575sfbm}. For the induction step, apply Corollary~\ref{cor:sa6f575sfbm}, with $m+r$ in place of $m$, to the function $(-1)^rf^{(r)}$, which lies in $\cD^{-(m+r)}\cap\cK^0_{-1}(I)\cap\cK^1(I)$ by \eqref{eq:sa6f575sfbem12} and Proposition~\ref{prop:ffprime32}.
\end{proof}

The asymptotic result established in Proposition~\ref{prop:8cxvy86} can be refined using the Euler--Maclaurin formula, as follows.

\begin{proposition}\label{prop:Maclaurin3}
Let $f$ lie in $\cC^r(\R_+)\cap\cD^{-1}\cap\cK^r$ for some $r\in\N^*$. Then the following expansion holds:
$$
\sum_{k=0}^{\infty}f(x+k) ~=~ \int_x^{\infty}f(t){\,}dt - \sum_{j=1}^{r-1}\frac{B_j}{j!}\, f^{(j-1)}(x) + O(f^{(r-1)}(x))\qquad\text{as $x\to\infty$},
$$
where $B_j$ denotes the $j$th Bernoulli number (with $B_1=-1/2$). If, in addition, $f\in\cD^{-m}_{\R_+}$ for some $m\in\N^*$, then $f^{(j)}(x)=o(x^{-m-j})$ as $x\to\infty$ for $j=0,\ldots,r-1$; in particular, the remainder is $o(x^{1-m-r})$.
\end{proposition}

\begin{proof}
Since $\cK^r\subset\cK^k$ for $k\leq r$, there exists $I\in\mathcal{I}$ such that $f$ lies in $\bigcap_{k=0}^r\cK^k(I)$. Applying Proposition~\ref{prop:sa6f575sfbm2} to $\pm f$ (with $m=1$), we see that $f^{(j)}$ lies in $\cD^{-(j+1)}\cap\cK^0$ and that $f^{(j)}(\infty)=0$ for $j=0,\ldots,r$. Similarly, if $f\in\cD^{-m}_{\R_+}$, then $f^{(j)}\in\cD^{-(m+j)}_{\R_+}$, and Corollary~\ref{cor:8asffds}(b) yields $f^{(j)}(x)=o(x^{-m-j})$ as $x\to\infty$ for $j=0,\ldots,r-1$.

Applying the Euler--Maclaurin formula (see, e.g., \cite[Section~8.15, Eq.~(11)]{Mil33} or \cite[Chapter~3, Section~6]{Nor24}), we obtain
\begin{equation}\label{eq:v98vfg}
\sum_{k=0}^{\infty}f(x+k) ~=~ \int_x^{\infty}f(t){\,}dt {\,}- \sum_{j=1}^r\frac{B_j}{j!}\, f^{(j-1)}(x)+R_r(x),
\end{equation}
where
$$
R_r(x) ~=~ (-1)^{r+1}\int_0^{\infty}\frac{B_r(t-\lfloor t\rfloor)}{r!}\, f^{(r)}(x+t)\, dt,
$$
and $B_r$ denotes the $r$th Bernoulli polynomial. The integral defining $R_r(x)$ is absolutely convergent, since the periodic Bernoulli function is bounded and $f^{(r)}$ is integrable at infinity.

Furthermore, since $f^{(r)}$ lies in $\cK^0\subset\cK^{-1}$ and $f^{(r-1)}$ vanishes at infinity, for sufficiently large $x$, we have
$$
|R_r(x)| ~\leq ~ C_r\int_x^{\infty}|f^{(r)}(t)|{\,}dt ~=~ C_r\,\Bigl|\int_x^{\infty}f^{(r)}(t)\, dt\Bigr| ~=~ C_r{\,}|f^{(r-1)}(x)|
$$
for some constant $C_r>0$. The term corresponding to $j=r$ in \eqref{eq:v98vfg} is therefore of the same order as the remainder and can be absorbed into it. 
\end{proof}

We observe from Proposition~\ref{prop:8sf6adfs}(a) that the classes $\cD^{-m}_{\S}$ are nested as follows:
$$
\cdots\,\subset\,\cD_{\S}^{-3}\,\subset\,\cD_{\S}^{-2}\,\subset\,\cD_{\S}^{-1}\,\subset\,\cD_{\S}^0\, .
$$
These inclusions naturally lead us to introduce the limiting set
$$
\cD^{-\infty}_{\S} ~=~ \lim_{m\to\infty}\cD^{-m}_{\S} ~=~ \bigcap_{m\in\N}\cD^{-m}_{\S}.
$$

The following result characterizes the set $\cD^{-\infty}\cap\cK^0$ in three equivalent ways, namely in terms of pointwise super-polynomial decay, logarithmic asymptotics, and exponential upper bounds with exponents that grow faster than the logarithm.

\begin{proposition}
Let $f\colon\R_+\to\R$. Then assertions (ii)--(iv) below are equivalent. If, in addition, $f$ lies in $\cK^0$, then they are also equivalent to (i).
\begin{itemize}
\item[(i)] $f$ lies in $\cD^{-\infty}_{\R_+}$.
\item[(ii)] For every $n\in\N$, we have $f(x)=o(x^{-n})$ as $x\to\infty$. Equivalently, for every polynomial $P$, we have $P(x)f(x)\to 0$ as $x\to\infty$.
\item[(iii)] We have
$$
\lim_{x\to\infty}\,\frac{-\ln (|f(x)|+e^{-x})}{\ln x} ~=~ \infty.
$$
(The addition of $e^{-x}$ ensures the limit is well defined even if $f$ vanishes.)
\item[(iv)] There exist $a>1$ and a function $g\colon [a,\infty)\to [0,\infty)$ such that
$$
\lim_{x\to\infty}\,\frac{g(x)}{\ln x}~=~\infty\quad\text{and}\quad |f(x)| ~\leq ~ e^{-g(x)} ~\text{for sufficiently large $x$.}
$$
\end{itemize}
\end{proposition}

\begin{proof}
(i) $\Leftrightarrow$ (ii). Here $f\in\cK^0$, and this equivalence follows immediately from Corollary~\ref{cor:8asffds}.

For the remaining equivalences, we may replace $f$ by $|f|$ and hence assume that $f\geq 0$, since assertions (ii)--(iv) involve $f$ only through $|f|$.

(ii) $\Rightarrow$ (iii). Let $M\in\N^*$. By (ii), for all sufficiently large $x$,
$$
f(x)+e^{-x} ~\leq ~ 2x^{-M},
$$
and hence
$$
\frac{-\ln(f(x)+e^{-x})}{\ln x} ~\geq ~ M-\frac{\ln 2}{\ln x} ~\geq ~ M-1.
$$
Since $M$ is arbitrary, (iii) follows.

(iii) $\Rightarrow$ (iv). By (iii), we have $f(x)+e^{-x}\to 0$ as $x\to\infty$. Hence there exists $a>1$ such that the function
$$
g(x) ~=~ -\ln(f(x)+e^{-x})\qquad (x\geq a)
$$
is positive. By (iii), we have $g(x)/\ln x\to\infty$ as $x\to\infty$, and clearly
$$
f(x) ~\leq ~ f(x) + e^{-x} ~=~ e^{-g(x)}.
$$

(iv) $\Rightarrow$ (ii). Let $n\in\N$. By (iv), for all sufficiently large $x$,
\begin{eqnarray*}
0 ~\leq ~ x^n f(x) &\leq & x^n e^{-g(x)}\\
&=& \exp\bigl(-(\textstyle{\frac{g(x)}{\ln x}}-n)\ln x\bigr)~\to ~ 0\qquad\text{as $x\to\infty$.}
\end{eqnarray*}
Thus (ii) holds.
\end{proof}

\begin{example}
The exponentially decaying functions $f(x)=e^{-ax}$, with $a>0$, clearly lie in $\cD^{-\infty}\cap\cK^0$, and we have
$$
\Phi^m f(x) ~=~ \frac{e^{-ax}}{(e^{-a}-1)^m}\qquad (x>0,~m\in\N).
$$
Similarly, the Gaussian functions $f(x)=e^{-ax^2}$, with $a>0$, lie in $\cD^{-\infty}\cap\cK^0$. Further examples are provided by the subexponentially decaying function $f(x)=e^{-\sqrt{x}}$ and, more generally, by the families $f(x)=e^{-x^{\alpha}}$ and $f(x)=e^{-x^{\alpha}\ln x}$, with $\alpha>0$. We can also consider the function
$$
f(x) ~=~ e^{-(\ln x)^2} ~=~ x^{-\ln x},
$$
which also lies in $\cD^{-\infty}\cap\cK^0$ but decays more slowly than the functions in the preceding families. Similarly, for any $\beta>1$, the function
$$
f(x) ~=~ e^{-(\ln(x+1))^{\beta}}
$$
lies in $\cD^{-\infty}\cap\cK^0$, whereas for $\beta=1$ it reduces to $f(x)=1/(x+1)$, which does not even lie in $\cD^{-1}_{\N^*}$.
\end{example}

%------------------------------------------------------------------------------------
\section{Principal Indefinite Sums Vanishing at Infinity}

As observed at the beginning of Section 3, any principal indefinite sum that vanishes at infinity has the form
$$
\Sigma g(x)-\Sigma g(\infty)\qquad (x>0)
$$
for some $g\in\cD^{-1}\cap\cK^0$. In this section, we revisit this concept in light of the results obtained in the previous section.

Using the inclusion in \eqref{eq:Ds0Ds1}, we observe that Theorems~\ref{thm:int11} and \ref{thm:int21} admit straightforward specializations to the case where $g$ lies in $\cD^{-1}_{\N^*}$ and $\cD^{-1}\cap\cK^0$, respectively (for earlier work, see \cite[Theorems 3.12 and 3.13]{MarZen22}). We include the proofs of the resulting statements here because, under these assumptions, the arguments become particularly simple and transparent.

\begin{theorem}[Uniqueness]\label{thm:int11S}
Let $g$ lie in $\cD^{-1}_{\N^*}$ and suppose that $f\colon\R_+\to\R$ is a solution to the equation $\Delta f=g$ that lies in $\cK^0$. Then $f(\infty)$ is finite and we have
\begin{equation}\label{eq:int11hatsumm0}
f(\infty) ~=~ f(1)-\Phi g(1).
\end{equation}
Moreover, $g$ lies in $\cD^{-1}_{\R_+}$ and $f$ is uniquely determined (up to an additive constant) by $g$ via the equation
\begin{equation}\label{eq:int11hatsumm}
f(x) ~=~ f(\infty)+\Phi g(x)\qquad (x>0).
\end{equation}
Furthermore, the series defining $\Phi g(x)$ converges uniformly on $\R_+$.
\end{theorem}

\begin{proof}
The following identities follow readily from telescoping sums:
\begin{eqnarray}
f(n) &=& f(1) +\sum_{k=1}^{n-1}g(k)\qquad (n\in\N^*),\label{eq:fnEf1Sum}\\
f(x+n) &=& f(x) + \sum_{k=0}^{n-1}g(x+k)\qquad (n\in\N, ~x>0).\label{eq:fxnEfxSum}
\end{eqnarray}
Since $g\in\cD^{-1}_{\N^*}$ and $f\in\cK^0$, \eqref{eq:fnEf1Sum} shows that $f(\infty)$ is finite. Letting $n\to\infty$ in \eqref{eq:fxnEfxSum}, we see that the series $\sum_{k=0}^{\infty}g(x+k)$ converges to $f(\infty)-f(x)$ for every $x>0$, and hence vanishes at infinity. Thus $g\in\cD^{-1}_{\R_+}$, and \eqref{eq:int11hatsumm} holds, with \eqref{eq:int11hatsumm0} as the special case $x=1$. Proposition~\ref{prop:765yc} then yields the uniform convergence.
\end{proof}

\begin{theorem}[Existence]\label{thm:int21summ}
Let $g$ lie in $\cD^{-1}\cap\cK^0$. Then there exists a unique (up to an additive constant) solution $f$ lying in $\cK^0$ to the difference equation $\Delta f=g$, and $f(\infty)$ is finite. Moreover,
\begin{equation}\label{eq:int21summ}
f(x) ~=~ f(\infty)+\Phi g(x)\qquad (x>0),
\end{equation}
and $f$ is increasing (resp.\ decreasing) on every interval $I\in\mathcal{I}$ on which $g$ is decreasing (resp.\ increasing). Furthermore, the series defining $\Phi g(x)$ converges uniformly on $\R_+$.
\end{theorem}

\begin{proof}
Let $g$ lie in $\cD^{-1}\cap\cK^0$. Then, for any $c\in\R$, the function $f=c+\Phi g$ lies in $\cK^0$ by Proposition~\ref{prop:2m1DpKpEgEq8} and satisfies $\Delta f=g$. The remainder of the statement follows immediately from the explicit form of $f$, together with Theorem~\ref{thm:int11S}.
\end{proof}

Now suppose that the function $g$ lies in $\cD^{-1}\cap\cK^0$. Then $g$ also lies in $\cD^0\cap\cK^0\subset\dom\,\Sigma$, so that $\Sigma g$ is well defined and lies in $\cK^0$ (more precisely, $\Sigma g$ is increasing on every interval $I\in\mathcal{I}$ on which $g$ is decreasing, and vice versa). Moreover, by Theorems~\ref{thm:int11S} and \ref{thm:int21summ}, we have
\begin{equation}\label{eq:987fds}
\Sigma g(x)-\Phi g(x) ~=~ \Sigma g(\infty) ~=~ -\Phi g(1).
\end{equation}
Consequently, the restriction of the operator $\Phi$ to $\cD^{-1}\cap\cK^0$ is precisely the translate of $\Sigma$ that vanishes at infinity. In particular, \emph{every principal indefinite sum that vanishes at infinity is of the form $\Phi g$ for some $g\in\cD^{-1}\cap\cK^0$}.

While Propositions~\ref{prop:8cxvy86} and \ref{prop:8cxvy86g} characterize the sets $\cD^{-1}\cap\cK^0$ and $\cD^{-(m+1)}\cap\cK^0$, respectively, in terms of summability and integrability, the following two results provide characterizations of these sets in terms of the map $\Sigma$.

\begin{proposition}\label{prop:315-charD-166}
The following two assertions are equivalent:
\begin{enumerate}
\item[(i)] $g$ lies in $\cD^{-1}\cap\cK^0$;
\item[(ii)] $\Sigma g$ exists and $\Sigma g(\infty)$ is finite.
\end{enumerate}
If either of these assertions holds, then \eqref{eq:987fds} holds and the series defining $\Phi g$ converges uniformly on $\R_+$.
\end{proposition}

\begin{proof}
Suppose condition (i) holds. Then $g\in\cD^0\cap\cK^0\subset\dom\,\Sigma$, and hence $\Sigma g$ exists. By using Theorems~\ref{thm:int11S} and \ref{thm:int21summ}, we immediately see that both condition (ii) and Eq.~\eqref{eq:987fds}  hold.

Conversely, suppose that condition (ii) is satisfied, which implies that $g\in\dom\,\Sigma\subset\cK^0$. It then follows immediately from the trivial identity
$$
\Sigma g(n) ~=~ \sum_{k=1}^{n-1}g(k)\qquad (n\in\N^*)
$$
that condition (i) also holds.
\end{proof}

\begin{proposition}\label{prop:as8d6f}
Let $m\in\N$. The following two assertions are equivalent:
\begin{enumerate}
\item[(i)] $g$ lies in $\cD^{-(m+1)}\cap\cK^0$;
\item[(ii)] $\Sigma g$ exists, $\Sigma g(\infty)$ is finite, and $\Sigma g-\Sigma g(\infty)$ lies in $\cD^{-m}\cap\cK^0$.
\end{enumerate}
\end{proposition}

\begin{proof}
If condition (i) holds, then $g\in\cD^{-1}\cap\cK^0$. By Proposition~\ref{prop:315-charD-166}, $\Sigma g$ exists, $\Sigma g(\infty)$ is finite, and \eqref{eq:987fds} holds. Moreover, Proposition~\ref{prop:8sf6adfs}(c) gives $\Phi g\in\cD^{-m}\cap\cK^0$.

Conversely, if condition (ii) holds, then Proposition~\ref{prop:315-charD-166} implies that \eqref{eq:987fds} holds. Moreover, Proposition~\ref{prop:8sf6adfs}(c) gives $g\in\cD^{-(m+1)}\cap\cK^0$.
\end{proof}

Before going on, let us consider a few examples to illustrate our results.

\begin{example}[The Polygamma Functions]\label{ex:242-Polyg43}
For any $\nu\in\N$, consider the function $g_{\nu}\,\colon\R_+\to\R$ defined by
$$
g_{\nu}(x) ~=~ D_x^{\nu}\,\frac{1}{x} ~=~ (-1)^{\nu}\,\frac{\nu !}{x^{\nu +1}}\qquad (x>0).
$$
Since $g_0$ lies in $\cD^0\cap\cK^0_{-1}(\R_+)\cap\cK^r(\R_+)$ for every $r\in\N^*$, Proposition~\ref{prop:sa6f575sfbm2} implies that
$$
g_{\nu}~\in ~\cD^{-\nu}\cap\cK^0_{(-1)^{\nu +1}}(\R_+).
$$
Thus, as mentioned in the Introduction, for $\nu\geq 1$, the series
$$
\psi^{(\nu)}(x) ~=~ (-1)^{\nu -1}\sum_{k=0}^{\infty}\frac{\nu !}{(x+k)^{\nu +1}} ~=~ \Phi g_{\nu}(x) 
$$
converges for any $x>0$. In fact, it converges uniformly on $\R_+$ by Proposition~\ref{prop:765yc} and may be differentiated term by term by Corollary~\ref{cor:sa6f575sfbm2}. Moreover, Proposition~\ref{prop:2m1DpKpEgEq8m} shows that
$$
\psi^{(\nu)}~\in ~\cD^{1-\nu}\cap\cK^0_{(-1)^{\nu}}(\R_+).
$$
It is also clear that both $g_{\nu}$ and $\psi^{(\nu)}$ lie in $\cC^{\infty}(\R_+)$.

The functions $\psi^{(\nu)}$, with $\nu\in\N^*$, are called \emph{polygamma functions} (see \cite[Section 10.3]{MarZen22} and \cite[Section 1.3]{SriCho12}). For $\nu\geq 1$, applying Proposition~\ref{prop:Maclaurin3} gives the following asymptotic expansion for $\psi^{(\nu)}$, valid for any $r\in\N$:
$$
\psi^{(\nu)}(x) ~=~ \sum_{j=0}^r\, (-1)^{\nu +j-1}\, B_j\,\frac{(\nu +j-1)!}{j!\, x^{\nu +j}} + O(x^{-(\nu +r+1)})\qquad\text{as $x\to\infty$}.
$$
In particular,
$$
\psi^{(\nu)}(x) ~\sim ~ (-1)^{\nu -1}\,\frac{(\nu -1)!}{x^{\nu}}\qquad\text{as $x\to\infty$}.
$$

We also observe that, for any $\nu\in\N^*$, the function $\psi^{(\nu)}$ admits the following integral representation:
$$
\psi^{(\nu)}(x) ~=~ (-1)^{\nu -1}\int_0^{\infty} \frac{t^{\nu}\, e^{-xt}}{1-e^{-t}}\, dt\qquad (x>0).
$$
Indeed, denoting the right-hand side by $I_{\nu}(x)$, we observe that $\Delta_x I_{\nu}(x)=g_{\nu}(x)$ and that $I_{\nu}(\infty)=0$. Hence, $I_{\nu}(x)=\Phi\Delta I_{\nu}(x) = \Phi g_{\nu}(x)=\psi^{(\nu)}(x)$ for $x>0$.

Finally, for any $\nu\in\N^*$, the function $\Sigma g_{\nu}$ exists. Moreover,
$$
\Sigma g_{\nu}(x)-\Sigma g_{\nu}(\infty) ~=~ \Phi g_{\nu}(x) ~=~ \psi^{(\nu)}(x)\qquad (x>0).\qedhere
$$
\end{example}

\begin{example}[The Hurwitz Zeta Function]\label{ex:242-Hurw43}
For any $x>0$, the \emph{Hurwitz zeta function} $s\mapsto\zeta(s,x)$ is defined for $s>1$ by the series
$$
\zeta(s,x) ~=~ \sum_{k=0}^{\infty}(x+k)^{-s}.
$$
When $x=1$, this function reduces to the Riemann zeta function $s\mapsto\zeta(s,1)=\zeta(s)$. For background, see \cite[Section 10.6]{MarZen22} and \cite[Section 2.2]{SriCho12}.

For any fixed $s>1$, we then have
$$
\zeta(s,x) ~=~ \Phi g_s(x)\quad\text{and}\quad g_s(x) ~=~ \Delta_x\zeta(s,x),
$$
where $g_s\colon\R_+\to\R$ is defined by $g_s(x)=-x^{-s}$ for $x>0$. We also observe that the Hurwitz zeta function generalizes the polygamma functions; indeed, for any $\nu\in\N^*$, we have
$$
\psi^{(\nu)}(x) ~=~ (-1)^{\nu -1}\nu !\,\zeta(\nu +1,x)\qquad (x>0).
$$
Combining Propositions~\ref{prop:8cxvy86g} and~\ref{prop:2m1DpKpEgEq8m}, we obtain
$$
g_s ~\in ~ \cD^{1-\lceil s\rceil}\cap\cK^0_1(\R_+)\quad\text{and}\quad\Phi g_s ~\in ~ \cD^{2-\lceil s\rceil}\cap\cK^0_{-1}(\R_+).
$$
These classes are optimal: since $s\leq\lceil s\rceil$, Proposition~\ref{prop:8cxvy86g} shows that $g_s$ does not lie in $\cD^{-\lceil s\rceil}_{\R_+}$, and hence $\Phi g_s$ does not lie in $\cD^{1-\lceil s\rceil}_{\R_+}$ by Proposition~\ref{prop:8sf6adfs}(c).

Using Proposition~\ref{prop:Maclaurin3}, we can readily recover the well-known asymptotic expansion for $\zeta(s,x)$, valid for any $r\in\N$:
$$
\zeta(s,x) ~=~ \frac{1}{s-1}\,\sum_{j=0}^r\tchoose{1-s}{j}\,\frac{B_j}{x^{s+j-1}}+O(x^{-(s+r)})\qquad\text{as $x\to\infty$}.
$$
In particular,
$$
\zeta(s,x) ~\sim ~ \frac{1}{(s-1)\, x^{s-1}}\qquad\text{as $x\to\infty$}.
$$
Proceeding as in Example~\ref{ex:242-Polyg43}, we can readily obtain the following integral representation:
$$
\zeta(s,x) ~=~ \frac{1}{\Gamma(s)}\int_0^{\infty}\frac{t^{s-1}e^{-xt}}{1-e^{-t}}\, dt\qquad (x>0).
$$
Finally, for any $s>1$, the function $\Sigma g_s$ exists. In particular, we have
$$
\Sigma g_s(x)-\Sigma g_s(\infty) ~=~ \Phi g_s(x) ~=~ \zeta(s,x)\qquad (x>0),
$$
and $-\Sigma g_s(\infty)=\Phi g_s(1)=\zeta(s)$.

More generally, for any $m\in\N^*$, Proposition~\ref{prop:8cxvy86g} shows that $g_s$ lies in $\cD^{-m}_{\R_+}$ if and only if $s>m$. In this case, the $m$-fold series~\eqref{eq:Phim44} associated with $-g_s$ is the \emph{Barnes multiple Hurwitz zeta function}
(see \cite{Bar04} and \cite[Section~2.1]{SriCho12})
$$
\zeta_m(s,x) ~=~ \sum_{k_1,\ldots,k_m\geq 0}(x+k_1+\cdots+k_m)^{-s} ~=~ \sum_{k=0}^{\infty}\tchoose{m-1+k}{m-1}\, (x+k)^{-s},
$$
so that $\Phi^m g_s=(-1)^{m+1}\zeta_m(s,\cdot)$, and the identity $\Delta\Phi=\mathrm{id}$ on $\cD^{-1}_{\R_+}$, applied to $\Phi^{m-1}g_s$, yields the classical identity
$$
\Delta_x\zeta_m(s,x) ~=~ -\zeta_{m-1}(s,x),
$$
with $\zeta_0(s,x)=x^{-s}$.
\end{example}

\begin{example}\label{ex:243-Arct}
The function $g\colon\R_+\to\R$, defined by
$$
g(x) ~=~ \frac{1}{x^2+1} ~=~ \Im\,\frac{1}{x-i}\qquad (x>0),
$$
lies in $\cD^{-1}\cap\cK^0_{-1}$ by Proposition~\ref{prop:8cxvy86} but not in $\cD^{-2}\cap\cK^0_{-1}$ by Corollary~\ref{cor:8asffds}(b). We then have
$$
\Sigma g(x) ~=~ \Phi g(x)-\Phi g(1)\qquad (x>0),
$$
where the function
$$
\Phi g(x) ~=~ -\sum_{k=0}^{\infty}\frac{1}{(x+k)^2+1} ~=~ \Im\,\psi(x-i)\qquad (x>0),
$$
lies in $\cD^0\cap\cK^0_1$, with $\psi$ denoting the analytic continuation of the digamma function to $\C\setminus (-\N)$. Furthermore, summation by residues (see, e.g., Howie \cite[Section 9.5]{How04}) yields
$$
\Phi g(1) ~=~ \frac{1}{2}(1-\pi\coth\pi).
$$
Finally, Proposition~\ref{prop:Maclaurin3} gives the following asymptotic expansion:
$$
\Phi g(x) ~=~ \arctan x-\frac{\pi}{2}-\frac{1}{2(x^2+1)}-\frac{x}{6(x^2+1)^2}+O(x^{-5})\qquad\text{as $x\to\infty$}.
$$
In particular, expanding the right-hand side in powers of $1/x$, we obtain
$$
\Phi g(x) ~=~ -\frac{1}{x}-\frac{1}{2x^2}+\frac{1}{6x^3}+\frac{1}{2x^4}+O(x^{-5})\qquad\text{as $x\to\infty$},
$$
and hence $\Phi g(x)\sim -1/x$ as $x\to\infty$.
\end{example}

\begin{remark}
Proposition~\ref{prop:Maclaurin3}, combined with \eqref{eq:987fds}, provides an acceleration scheme for computing $\Sigma g(\infty)=-\Phi g(1)$ for any $g\in\cC^r(\R_+)\cap\cD^{-1}\cap\cK^r$, where $r\in\N^*$: one computes $\sum_{k=1}^{N-1}g(k)$ and then approximates the tail by
$$
\sum_{k=0}^{\infty}g(N+k) ~=~ \int_N^{\infty}g(t){\,}dt - \sum_{j=1}^{r-1}\frac{B_j}{j!}\, g^{(j-1)}(N) + O(g^{(r-1)}(N))\qquad\text{as $N\to\infty$}.
$$
By Proposition~\ref{prop:Maclaurin3}, the error term is $o(N^{1-m-r})$ whenever $g$ lies in $\cD^{-m}_{\R_+}$ for some $m\in\N^*$; in particular, it is always $o(N^{-r})$. This applies, for instance, to the functions considered in Examples~\ref{ex:242-Polyg43}--\ref{ex:243-Arct}.
\end{remark}

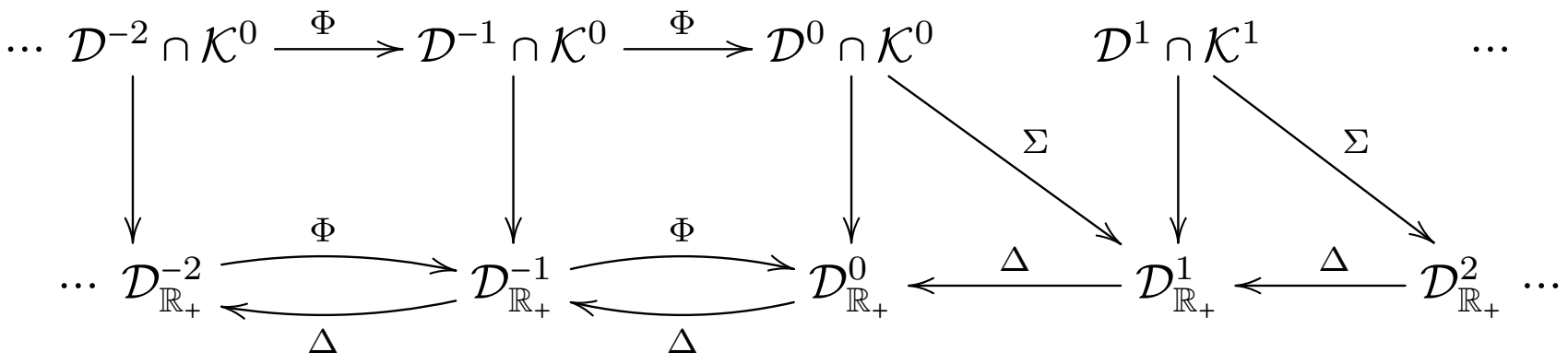
\begin{figure}[htbp]
\centering
$$
\xymatrix @C=2.6em @R=3.2em
{
\cdots ~\,\cD^{-2}\cap\cK^0 \ar[r]^{\Phi} \ar[d] & \cD^{-1}\cap\cK^0 \ar[r]^{\Phi} \ar[d] & \cD^0\cap\cK^0 \ar[d] \ar[dr]^{\Sigma} & \cD^1\cap\cK^1 \ar[d] \ar[dr]^{\Sigma} & \cdots \\
\cdots ~\,\cD^{-2}_{\R_+} \ar@/^/[r]^{\Phi} & \cD^{-1}_{\R_+} \ar@/^/[l]^{\Delta} \ar@/^/[r]^{\Phi} & \cD^0_{\R_+} \ar@/^/[l]^{\Delta} & \cD^1_{\R_+} \ar[l]_{\Delta} & \cD^2_{\R_+}~\cdots \ar[l]_{\Delta}
}
$$
\caption{Classes considered and the maps connecting them (vertical arrows denote inclusions).}
\label{fig:PwPa}
\end{figure}

In the previous section, we introduced iterates of the operator $\Phi$ to describe the class $\cD^{-m}_{\R_+}$ for every $m\in\N^*$. Similarly, we may consider iterates of $\Sigma$ to investigate \emph{repeated principal indefinite sums}, as studied in \cite{LamMar}. The following proposition establishes an interesting relation between these iterates and specifies conditions under which this relation holds. It is worth noting, however, that, in the present context, the most natural choice of map to consider for defining principal indefinite sums remains the translate $\Phi$ of $\Sigma$, since it maps $\cD^{-(m+1)}\cap\cK^0$ into $\cD^{-m}\cap\cK^0$ and can therefore be iterated naturally. Figure~\ref{fig:PwPa} illustrates the various classes considered, with arrows labeled by the corresponding maps.

We first recall two useful results.

\begin{lemma}[{see \cite[Proposition 2.5]{LamMar}}]\label{lemma:tzi1}
If $g$ lies in $\cD^p\cap\cK^{p+m}$ for some $m,p\in\N$, then $\Sigma^{m+1}g$ exists and lies in $\cD^{p+m+1}\cap\cK^{p+m}$.
\end{lemma}

\begin{lemma}[{see \cite[Proposition 5.7]{MarZen22}}]\label{lemma:tzi12}
Let $g_1$ and $g_2$ lie in $\cD^p\cap\cK^p$ for some $p\in\N$ and let $c_1,c_2\in\R$. If $c_1g_1+c_2g_2$ lies in $\cD^p\cap\cK^p$, then
$$
\Sigma (c_1g_1+c_2g_2) ~=~ c_1\,\Sigma g_1+c_2\,\Sigma g_2. 
$$ 
\end{lemma}

\begin{proposition}\label{prop:RelPhiSig3}
Let $g\in\cK^m$ for some $m\in\N$. Then the following two assertions are equivalent:
\begin{enumerate}
\item[(i)] $g$ lies in $\cD^{-(m+1)}\cap\cK^m$;
\item[(ii)] $\Sigma\Phi^m g$ exists and $\Sigma\Phi^m g(\infty)$ is finite.
\end{enumerate}
If either of these assertions holds, then $\Sigma^{m+1}g$ exists and
\begin{equation}\label{eq:SigPhimm4}
\Sigma^{m+1}g(x) ~=~ \Phi^{m+1}g(x)-\sum_{j=0}^m\tchoose{x-1}{m-j}\,\Phi^{j+1}g(1)
\end{equation}
and
$$
\Sigma\Phi^mg(\infty) ~=~ -\Phi^{m+1}g(1).
$$
\end{proposition}

\begin{proof}
Suppose that assertion (i) holds. Since $g$ lies in $\cD^0\cap\cK^m$, it follows from Lemma~\ref{lemma:tzi1} (with $p=0$) that $\Sigma^{m+1} g$ exists. Moreover, by Proposition~\ref{prop:8sf6adfs}(c), the function $\Phi^mg$ lies in $\cD^{-1}\cap\cK^m$ (recall also that $\Phi f\in\cK^m$ whenever $f\in\cD^{-1}\cap\cK^m$). Hence, by Proposition~\ref{prop:315-charD-166}, the function $\Sigma\Phi^m g$ exists, has a finite limit at infinity, and satisfies
$$
\Sigma\Phi^m g(x)-\Phi^{m+1}g(x) ~=~ \Sigma\Phi^m g(\infty) ~=~ -\Phi^{m+1}g(1).
$$
This proves assertion (ii), together with the final identity.

Conversely, suppose that assertion (ii) holds. Propositions~\ref{prop:315-charD-166} and \ref{prop:2m1DpKpEgEq8m} yield $\Phi^m g\in\cD^{-1}\cap\cK^m$, from which assertion (i) follows by Proposition~\ref{prop:8sf6adfs}(c). 

Let us now prove the formula in \eqref{eq:SigPhimm4} by induction on $m$. The statement holds for $m=0$ by Proposition~\ref{prop:315-charD-166}. Suppose it holds for some $m\in\N$, and let us prove it for $m+1$.

Assume that assertion (i) holds, that is, $g\in\cD^{-(m+2)}\cap\cK^{m+1}$, so that $\Sigma^{m+2}g$ exists. Using the induction hypothesis and Lemma~\ref{lemma:tzi12}, we obtain
\begin{eqnarray*}
\Sigma^{m+2}g(x) ~=~ \Sigma_x\,\Sigma^{m+1}g(x) &=& \Sigma_x\,\Phi^{m+1}g(x)-\sum_{j=0}^m\Big(\Sigma_x\tchoose{x-1}{m-j}\Big)\,\Phi^{j+1}g(1)\\
&=& \Sigma_x\,\Phi^{m+1}g(x)-\sum_{j=0}^m\tchoose{x-1}{m+1-j}\,\Phi^{j+1}g(1).
\end{eqnarray*}
To justify the application of Lemma~\ref{lemma:tzi12}, we observe that both $\Phi^{m+1}g$ and every polynomial of degree at most $m$, as well as their sum, lie in $\cD^{m+1}\cap\cK^{m+1}$.

Finally, Proposition~\ref{prop:315-charD-166} yields
\begin{eqnarray*}
\Sigma^{m+2}g(x) &=& \Phi^{m+2}g(x)-\Phi^{m+2}g(1)-\sum_{j=0}^m\tchoose{x-1}{m+1-j}\,\Phi^{j+1}g(1)\\
&=& \Phi^{m+2}g(x)-\sum_{j=0}^{m+1}\tchoose{x-1}{m+1-j}\,\Phi^{j+1}g(1).
\end{eqnarray*}
This completes the proof.
\end{proof}

\begin{remark}
Identity \eqref{eq:SigPhimm4} can also be derived directly from the characterization of repeated principal indefinite sums established in \cite[Proposition~4.2]{LamMar}. Indeed, suppose that $g$ lies in $\cD^{-(m+1)}\cap\cK^m$ and consider the function $f=\Phi^{m+1}g$. By Proposition~\ref{prop:8sf6adfs}(e) and the identity $\Delta\Phi=\mathrm{id}$ on $\cD^{-1}_{\R_+}$, we have
$$
\Delta^{m+1}f ~=~ g\quad\text{and}\quad\Delta^kf ~=~ \Phi^{m+1-k}g\qquad (k=0,\ldots,m),
$$
and these functions lie in $\cK^m$ by Proposition~\ref{prop:2m1DpKpEgEq8m} (applied to $\pm g$). Since $g$ lies in $\cD^0\cap\cK^m$, it then follows from \cite[Proposition~4.2]{LamMar} (with $p=0$) that $f=P_m+\Sigma^{m+1}g$ for some polynomial $P_m$ of degree at most $m$, namely (see \cite[Eq.~(23)]{LamMar})
$$
P_m(x) ~=~ \sum_{j=0}^m\tchoose{x-1}{j}\,\Delta^jf(1) ~=~ \sum_{j=0}^m\tchoose{x-1}{j}\,\Phi^{m+1-j}g(1) ~=~ \sum_{j=0}^m\tchoose{x-1}{m-j}\,\Phi^{j+1}g(1).
$$
This is precisely \eqref{eq:SigPhimm4}.
\end{remark}

\begin{example}
Consider the function $g\,\colon\R_+\to\R$ defined by
$$
g(x) ~=~ D^2_x\,\frac{1}{x} ~=~ \frac{2}{x^3}{\,},
$$
which lies in $\cD^{-2}\cap\cK^1$. Applying Proposition~\ref{prop:RelPhiSig3} to $g$ (with $m=0$ and $m=1$), we obtain
\begin{eqnarray*}
\Sigma g(x) &=& \Phi g(x)-\Phi g(1),\\
\Sigma^2 g(x) &=& \Phi^2 g(x)-(x-1)\Phi g(1)-\Phi^2g(1).
\end{eqnarray*}
Moreover, we have
\begin{eqnarray*}
\Phi g(x) &=& -\sum_{k=0}^{\infty}g(x+k) ~=~ \psi''(x),\\
\Phi^2g(x) &=& \sum_{k=0}^{\infty}(k+1)\, g(x+k) ~=~ 2\,\psi'(x)+(x-1)\,\psi''(x).
\end{eqnarray*}
It follows that
$$
\Sigma^2 g(x) ~=~ 2(\psi'(x)-\psi'(1))+(x-1)(\psi''(x)-\psi''(1))\qquad (x>0).
$$
Furthermore, Proposition~\ref{prop:RelPhiSig3} yields
$$
\Sigma\psi''(\infty) ~=~ \Sigma\Phi g(\infty) ~=~ -\Phi^2g(1) ~=~ -2\psi'(1).
$$
Recall also that $\psi'(1)=\pi^2/6$ and $\psi''(1)=-2\,\zeta(3)$.
\end{example}

\begin{remark}
We observe that, by applying the classical upper negation identity followed by Chu--Vandermonde's convolution (see \cite[Section 5.1]{GraKnuPat94}), we can readily rewrite the identity in \eqref{eq:SigPhimm4} as
$$
\Sigma^{m+1}g(x) ~=~ \Phi^{m+1}g(x)+\sum_{k=1}^{\infty}\tchoose{x-k-1}{m}\, g(k),
$$
where the series is clearly a polynomial of degree at most $m$ in $x$ (cf.\ Proposition~\ref{prop:8cxvy86g}(ii)).
\end{remark}

We conclude this section with the following result, which establishes differentiability properties of principal indefinite sums defined by the map $\Sigma$. For any $s\in\R$, we set $s_+=\max\{0,s\}$.

\begin{proposition}\label{prop:SiPhrr4}
Let $g$ lie in $\cC^r(\R_+)\cap\cD^p\cap\cK^{\max\{p,r\}}$ for some $p\in\Z$ and $r\in\N$. Then the following assertions hold.
\begin{enumerate}
\item[(a)] $\Sigma g$ lies in $\cC^r(\R_+)\cap\cD^{p_++1}\cap\cK^{\max\{p,r\}}$. Moreover, if $p\leq -1$, then $\Phi g$ lies in $\cC^r(\R_+)\cap\cD^{p+1}\cap\cK^r$.
\item[(b)] $g^{(r)}$ lies in $\cC^0(\R_+)\cap\cD^{p-r}\cap\cK^{(p-r)_+}$.
\item[(c)] $\Sigma g^{(r)}$ lies in $\cC^0(\R_+)\cap\cD^{(p-r)_++1}\cap\cK^{(p-r)_+}$, $(\Sigma g)^{(r)}$ lies in $\cC^0(\R_+)\cap\cD^{p_+-r+1}\cap\cK^{(p-r)_+}$ (and even in $\cD^{p-r+1}$ if $r\geq 1$; see (d)), and we have
$$
(\Sigma g)^{(r)}(x)-\Sigma g^{(r)}(x) ~=~ (\Sigma g)^{(r)}(1)\qquad (x>0).
$$
Moreover, if $p\leq -1$, then $(\Phi g)^{(r)}=\Phi g^{(r)}$ and this function lies in $\cC^0(\R_+)\cap\cD^{p-r+1}\cap\cK^0$.
\item[(d)] We have
$$
(\Sigma g)^{(r)}(x) ~=~ \lim_{n\to\infty}D^rf_n^{p_+}[g](x)\qquad (x>0), 
$$
and the convergence is uniform on any bounded subset of $\R_+$. Moreover, if $r>p$, then
$$
\Sigma g^{(r)}(\infty)+\Phi g^{(r)}(1) ~=~ 0.
$$
Furthermore, if $r\geq 1$ and $r>p$, then
$$
(\Sigma g)^{(r)}(x) ~=~ \Phi g^{(r)}(x) ~=~ -\sum_{k=0}^{\infty}g^{(r)}(x+k)\qquad (x>0), 
$$
where the series converges uniformly on $\R_+$.
\end{enumerate}
\end{proposition}

\begin{proof}
(a) The first assertion was proved in \cite[Proposition~7.1]{MarZen22} when $p\geq 0$. It also holds when $p\leq -1$, since in this case $g$ lies in $\cC^r(\R_+)\cap\cD^0\cap\cK^r$. The second assertion follows from Eq.~\eqref{eq:987fds} and Propositions~\ref{prop:8sf6adfs}(c) and \ref{prop:2m1DpKpEgEq8m}.

(b) If $r\leq p$, the assertion follows from Proposition~\ref{prop:ffprime324}. Otherwise, Propositions~\ref{prop:ffprime32} and \ref{prop:ffprime324} show that $h=g^{(p_+)}$ lies in $\cD^{p-p_+}\cap\cK^{r-p_+}$, and Proposition~\ref{prop:sa6f575sfbm2}, applied to $\pm h$, yields $g^{(r)}=h^{(r-p_+)}\in\cD^{p-r}\cap\cK^0$.

(c) The first assertion follows from (b), while the second follows from (a) and Proposition~\ref{prop:sa6f575sfbm2}. The third assertion was established in \cite[Proposition~7.7]{MarZen22}. The last one follows from Corollary~\ref{cor:sa6f575sfbm2} and an application of Proposition~\ref{prop:315-charD-166} to $g^{(r)}$.

(d) The first assertion was established in \cite[Theorem~7.5]{MarZen22}. If $r>p$, then $g^{(r)}\in\cD^{-1}\cap\cK^0$ by (b), and the second assertion follows from \eqref{eq:987fds}. If, moreover, $r\geq 1$, then $(\Sigma g)^{(r)}-\Phi g^{(r)}$ is constant by (c) and \eqref{eq:987fds}, and vanishes at infinity by (c); the uniform convergence follows from Proposition~\ref{prop:765yc}.
\end{proof}

%------------------------------------------------------------------------------------
\section{Some Properties of Principal Indefinite Sums}

In this section, we revisit some important properties of principal indefinite sums that can be viewed as analogues of classical properties of the log-gamma function, and examine their specific implications for principal indefinite sums that vanish at infinity. As in the preceding section, we include proofs whenever the present setting allows for shorter arguments.

\subsection{Analogue of Gauss' Limit} As recalled in the Introduction, the \emph{analogue of Gauss' limit} is given explicitly by Eqs.~\eqref{eq:SigmagDef55} and \eqref{eq:fnpg55}. In the present setting where $g$ lies in $\cD^{-1}\cap\cK^0$ and $p=0$, this property reduces to \eqref{eq:987fds}, that is,
$$
\Sigma g(x) ~=~ \Phi g(x)-\Phi g(1) \qquad (x>0).
$$

It was established (see \cite[Section 9.6]{MarZen22} and \cite[Section 3]{MarZen24}) that, under suitable assumptions, the analogue of Gauss' limit remains valid after differentiating both sides. In the present setting, Proposition~\ref{prop:SiPhrr4} gives the following: If $g$ lies in $\cC^r(\R_+)\cap\cD^{-1}\cap\cK^r$, for some $r\in\N^*$, then
$$
(\Sigma g)^{(r)}(x) ~=~ (\Phi g)^{(r)}(x) ~=~ \Phi g^{(r)}(x)\qquad (x>0).
$$

\subsection{Analogue of Raabe's Formula} The \emph{analogue of Raabe's formula}, which was introduced in \cite[Section 8.5]{MarZen22} (see also \cite[Section 5]{MarZen24}), states that if $g$ lies in $\cC^0(\R_+)\cap\dom\,\Sigma$, then
$$
\int_x^{x+1}\Sigma g(t)\, dt ~=~ \sigma[g] +\int_1^xg(t)\, dt\qquad (x>0),
$$
where $\sigma[g]$ is the \emph{asymptotic constant associated with $g$} and defined by
$$
\sigma[g] ~=~ \int_1^2\Sigma g(t)\, dt.
$$

We note that the continuity assumption can be weakened to local integrability, in which case $\sigma[g]$ is defined by the same formula. Indeed, $\Sigma g$ is then locally integrable, being the limit, uniform on bounded subsets of $\R_+$, of the locally integrable functions $f_n^p[g]$ (Theorem~\ref{thm:int21}), and the analogue of Raabe's formula follows since both sides are locally absolutely continuous in $x$, have the same derivative almost everywhere, and coincide at $x=1$. In the present setting, the analogue of Raabe's formula can then be stated as follows.

\begin{proposition}[Analogue of Raabe's Formula]\label{prop:Raabe3}
Suppose $g$ lies in $L^1_{\mathrm{loc}}(\R_+)\cap\cD^{-1}\cap\cK^0$. Then
$$
\int_x^{x+1}\Phi g(t)\, dt ~=~ -\int_x^{\infty}g(t){\,}dt\qquad (x>0)
$$
and
$$
\sigma[g] ~=~ -\Phi g(1)-\int_1^{\infty}g(t){\,}dt,
$$
or equivalently,
$$
\sigma[g] ~=~ \sum_{k=1}^{\infty}g(k)-\int_1^{\infty}g(t){\,}dt ~=~ \int_1^{\infty}(g(\lfloor t\rfloor)-g(t))\, dt.
$$
\end{proposition}

\begin{proof}
Let $x>0$. By Proposition~\ref{prop:765yc}, the series defining $\Phi g$ converges uniformly on $[x,x+1]$, so we may integrate it term by term. We obtain
\begin{eqnarray*}
\int_x^{x+1}\Phi g(t)\, dt &=& -\sum_{k=0}^{\infty}\int_x^{x+1}g(t+k)\, dt ~=~ -\sum_{k=0}^{\infty}\int_{x+k}^{x+k+1}g(t)\, dt\\
&=& -\int_x^{\infty}g(t){\,}dt.
\end{eqnarray*}
Taking $x=1$ and invoking \eqref{eq:987fds}, we obtain the first claimed expression for $\sigma[g]$. The second follows immediately.
\end{proof}

\begin{example}
As a simple illustration, for any $\nu\in\N^*$, we have (see \cite[Section 10.3]{MarZen22})
\begin{eqnarray*}
\int_x^{x+1}\psi^{(\nu)}(t)\, dt &=& \Delta\psi^{(\nu -1)}(x) ~=~ g_{\nu -1}(x)\\
&=& (-1)^{\nu -1}\,\frac{(\nu -1) !}{x^{\nu}}\qquad (x>0),
\end{eqnarray*}
and
$$
\sigma[g_{\nu}] ~=~ g_{\nu -1}(1)-\psi^{(\nu)}(1) ~=~ (-1)^{\nu}\,\Gamma(\nu)\,\bigl(\nu\,\zeta(\nu +1)-1\bigr).
$$

\smallskip

Similarly, for any $s>1$, we have (see \cite[Section 10.6]{MarZen22})
$$
\int_x^{x+1}\zeta(s,t)\, dt ~=~ \frac{x^{1-s}}{s-1}\qquad (x>0),
$$
and
$$
\sigma[g_s] ~=~ \frac{1}{s-1}-\zeta(s).\qedhere
$$
\end{example}

\subsection{Generalized Stirling's Formula} In the context of principal indefinite sums, the \emph{generalized Stirling formula} was introduced in \cite[Section 6.4]{MarZen22} (see also \cite[Section 7]{MarZen24}) as follows. Let $g$ lie in $\cC^0(\R_+)\cap\cD^p\cap\cK^p$ for some $p\in\N$. Then
$$
\Sigma g(x)-\int_1^xg(t)\, dt+\sum_{j=1}^pG_j\,\Delta^{j-1}g(x) ~\to ~ \sigma[g]\qquad\text{as $x\to\infty$},
$$
where $G_j=\int_0^1\tchoose{t}{j}{\,}dt$ is the $j$th Gregory coefficient. As before, the continuity assumption can be weakened to local integrability (see the proofs of \cite[Corollary~6.12 and Theorem~6.13]{MarZen22}).

It was also shown in \cite[Section 6.4]{MarZen22} that, when $g$ lies in $\cD^{-1}\cap\cK^0$, the generalized Stirling formula simplifies to
$$
\Sigma g(x) ~\to ~ \Sigma g(\infty) ~=~ -\Phi g(1) \qquad\text{as $x\to\infty$}.
$$
If, in addition, $g$ is locally integrable, the preceding limit can equivalently be written as
$$
\Sigma g(x)-\int_1^xg(t)\, dt ~\to ~ \sigma[g] ~=~ \Sigma g(\infty)-\int_1^{\infty}g(t){\,}dt \qquad\text{as $x\to\infty$}.
$$
%Thus, no genuinely new results are obtained in this setting, since the properties established here can be immediately derived from previous results.

\subsection{Analogue of Gauss' Multiplication Formula} Let $g\in\dom\,\Sigma$ and let $m\in\N^*$. Define the function $g_m\colon\R_+\to\R$ by the equation
$$
g_m(x) ~=~ g\Bigl(\frac{x}{m}\Bigr)\qquad (x>0).
$$
The analogue of Gauss' multiplication formula was established in \cite[Section 8.6]{MarZen22} (see also \cite[Section 8]{MarZen24}). It states that
$$
\sum_{j=0}^{m-1}\Sigma g\Bigl(\frac{x+j}{m}\Bigr) ~=~ \sum_{j=1}^m\Sigma g\Bigl(\frac{j}{m}\Bigr)+\Sigma g_m(x)\qquad (x>0).
$$
In this setting, it reduces to the classical multiplication formula for N\"orlund's principal solutions (see \cite[p.~44]{Nor24} and \cite[Section~8.1]{Mil33}), which we state here under the sole assumption that $g$ lies in $\cD^{-1}\cap\cK^0$.

\begin{proposition}[Analogue of Gauss' Multiplication Formula]\label{prop:GauMultF7}
Let $g\in\cD^{-1}\cap\cK^0$ and $m\in\N^*$. Then $g_m\in\cD^{-1}\cap\cK^0$ and
\begin{equation}\label{eq:AnGaMuFo3}
\sum_{j=0}^{m-1}\Phi g\Bigl(\frac{x+j}{m}\Bigr) ~=~ -\sum_{k=0}^{\infty}g\Bigl(\frac{x+k}{m}\Bigr) ~=~ \Phi g_m(x)\qquad (x>0),
\end{equation}
or equivalently,
\begin{equation}\label{eq:AnGaMuFo34}
\sum_{j=0}^{m-1}\Phi g\Bigl(x+\frac{j}{m}\Bigr) ~=~ -\sum_{k=0}^{\infty}g\Bigl(x+\frac{k}{m}\Bigr) ~=~ \Phi g_m(mx)\qquad (x>0).
\end{equation}
In particular,
$$
\sum_{j=1}^m\Phi g\Bigl(\frac{j}{m}\Bigr) ~=~ -\sum_{k=1}^{\infty}g\Bigl(\frac{k}{m}\Bigr) ~=~ \Phi g_m(1).
$$
\end{proposition}

\begin{proof}
The function $g_m$ clearly lies in $\cK^0$. The integral test for convergence used in Proposition~\ref{prop:8cxvy86} immediately implies that $g_m\in\cD^{-1}\cap\cK^0$. Observing that $g\in\cK^0\subset\cK^{-1}$, we now have
$$
\sum_{j=0}^{m-1}\Phi g\Bigl(\frac{x+j}{m}\Bigr) ~=~ -\sum_{k=0}^{\infty}\,\sum_{j=0}^{m-1} g\Bigl(\frac{x+j+mk}{m}\Bigr).
$$
Re-indexing the double sum by setting $n=j+mk$, we see that it coincides with the expression on the right-hand side of \eqref{eq:AnGaMuFo3}. The particular case follows by setting $x=1$.
\end{proof}

In the special case where $m=2$, the identity in \eqref{eq:AnGaMuFo34} reduces to
$$
\Phi g(x) + \Phi g\Bigl(x+\frac{1}{2}\Bigr) ~=~ -\sum_{k=0}^{\infty}g\Bigl(x+\frac{k}{2}\Bigr)\qquad (x>0).
$$

We also observe that when $g$ lies in $\cC^r(\R_+)\cap\cD^{-1}\cap\cK^r$, the function $g^{(r)}$ lies in $\cD^{-1}\cap\cK^0$ by Proposition~\ref{prop:SiPhrr4}(b), and hence Proposition~\ref{prop:GauMultF7} applies to $g^{(r)}$. This gives
$$
\sum_{j=0}^{m-1}\Phi g^{(r)}\Bigl(\frac{x+j}{m}\Bigr) ~=~ -\sum_{k=0}^{\infty}g^{(r)}\Bigl(\frac{x+k}{m}\Bigr)\qquad (x>0),
$$
which is also what one obtains by differentiating both sides of \eqref{eq:AnGaMuFo3} $r$ times.

\begin{example}\label{ex:psizeta44}
As a simple illustration, for any $\nu\in\N^*$, we have
$$
\sum_{j=0}^{m-1}\psi^{(\nu)}\Bigl(\frac{x+j}{m}\Bigr) ~=~ m^{\nu +1}\,\psi^{(\nu)}(x)\qquad (x>0).
$$
Similarly, for any $s>1$, we have
$$
\sum_{j=0}^{m-1}\zeta\Bigl(s,\frac{x+j}{m}\Bigr) ~=~ m^s\,\zeta(s,x)\qquad (x>0).\qedhere
$$
\end{example}

The following corollary shows how our preceding results enable us to recover the Riemann-sum characterization of an improper integral. (In \cite[Section 8.1]{Mil33}, the reverse implication is used: Raabe's formula is derived there from the multiplication formula and the Riemann-sum limit.)

\begin{corollary}
Let $g\in\cD^{-1}\cap\cK^0$. If $g$ is locally Riemann integrable, then so is $\Phi g$, and we have
$$
\lim_{m\to\infty}\, \frac{1}{m}\,\sum_{k=0}^{\infty}g\Bigl(x+\frac{k}{m}\Bigr) ~=~ \lim_{m\to\infty}\, {-}\frac{1}{m}\,\Phi g_m(mx) ~=~ \int_x^{\infty}g(t)\, dt.
$$
\end{corollary}

\begin{proof}
That $\Phi g$ is locally Riemann integrable follows from Proposition~\ref{prop:765yc}. Now, substituting $mx$ for $x$ in \eqref{eq:AnGaMuFo3} and dividing both sides by $m$, we obtain the following Riemann sum:
$$
\frac{1}{m}\,\Phi g_m(mx) ~=~ \frac{1}{m}\,\sum_{j=0}^{m-1}\Phi g\Bigl(x+\frac{j}{m}\Bigr).
$$
Letting $m\to\infty$ and then applying Proposition~\ref{prop:Raabe3}, we conclude that the right-hand side converges to
$$
\int_0^1\Phi g(x+t)\, dt ~=~ \int_x^{x+1}\Phi g(t)\, dt ~=~ -\int_x^{\infty}g(t)\, dt.
$$
This completes the proof.
\end{proof}

\section*{Declaration of generative AI use}

The authors used ChatGPT (OpenAI) and Claude (Anthropic) to improve the language and readability of the text and to help identify potential errors or gaps in the proofs. All suggestions and potential issues identified by these tools were independently reviewed and, where necessary, addressed by the authors. All mathematical results, proofs, and arguments are the authors' own, and the authors take full responsibility for the content.

%------------------------------------------------------------------------------------

\end{document}